\documentclass[11pt,reqno]{amsart}
\usepackage[a4paper,hmargin=25mm,vmargin=24mm]{geometry}
\usepackage[T1]{fontenc}
\usepackage{lmodern}
\usepackage{amsmath,amssymb,amsthm,mathtools}
\usepackage{graphicx,xcolor}
\usepackage{microtype}
\usepackage[hidelinks]{hyperref}
\hypersetup{pdfauthor={David Kalaj and Deguang Zhong},
pdftitle={Hyperbolic harmonic extensions of circle homeomorphisms}}

\newtheorem{maintheorem}{Theorem}

\newtheorem{theorem}{Theorem}[section]
\newtheorem{lemma}[theorem]{Lemma}
\newtheorem{proposition}[theorem]{Proposition}
\newtheorem{corollary}[theorem]{Corollary}
\theoremstyle{remark}
\newtheorem{remark}[theorem]{Remark}

\newcommand{\R}{\mathbb R}
\newcommand{\C}{\mathbb C}
\newcommand{\HH}{\mathbb H}
\newcommand{\Sph}{\mathbb S}
\newcommand{\cH}{\mathcal H}
\newcommand{\dist}{\operatorname{dist}}
\newcommand{\id}{\operatorname{id}}
\newcommand{\dd}{\,d}
\newcommand{\ii}{\mathrm i}
\newcommand{\D}{\mathbb D}
\newcommand{\T}{\mathbb T}
\newcommand{\cX}{\mathcal X}
\newcommand{\Hopf}{\operatorname{Hopf}}

\newcommand{\re}{\operatorname{Re}}
\newcommand{\im}{\operatorname{Im}}
\newcommand{\Db}{\overline{\D}}
\newcommand{\unorm}[1]{\lVert #1\rVert_\infty}
\newcommand{\norm}[1]{\lVert #1\rVert}
\newcommand{\eps}{\varepsilon}
\newcommand{\arxiv}[1]{\href{https://arxiv.org/abs/#1}{arXiv:#1}}

\title[Hyperbolic harmonic extensions]{Hyperbolic harmonic extensions of circle homeomorphisms}
\author{David Kalaj}
\address[David Kalaj]{Faculty of Natural Sciences and Mathematics, University of Montenegro,
81000 Podgorica, Montenegro}
\email{davidk@ucg.ac.me}
\author{Deguang Zhong}
\address[Deguang Zhong]{Institute of Applied Mathematics, Shenzhen Polytechnic University,
Shenzhen 518055, China}
\email{huachengzhon@163.com}
\date{}

\begin{document}
\raggedbottom
\begin{abstract}
Every homeomorphism of the circle extends to a harmonic diffeomorphism
of the hyperbolic disk onto itself. We may prescribe the image of
one interior point and the differential there, provided it is a
similarity of hyperbolic scale greater than one with the same
orientation as the boundary map. Even with these data fixed, there
are continuum many extensions. Scale one occurs precisely for
hyperbolic isometries.

More generally, a continuous circle map is the boundary trace of
a harmonic diffeomorphism of the hyperbolic disk onto itself if
and only if it is weakly monotone of degree $\pm1$. Even when the
trace collapses arcs to points, each admissible choice of interior
data with scale greater than one yields continuum many extensions.

The proof uses harmonic approximation on starlike domains.
Interpolation on the circle controls the scale, while a
factorization of maps close to the identity allows us to prescribe
the angle of the differential. As an application, we answer a
question of Fern\'andez and Mira on prescribing the boundary trace
of the hyperbolic Gauss map of a complete surface of constant mean
curvature $1/2$ in $\HH^2\times\R$.
\end{abstract}
\maketitle

\section{Introduction}\label{sec1}

Schoen \cite{S1993} conjectured that every quasisymmetric homeomorphism
of the circle admits a unique quasiconformal harmonic extension to
the hyperbolic disk. Li and Tam \cite{LT1993a,LT1993b} proved
uniqueness in this class, and Markovi\'c \cite{M2017} established
existence for all quasisymmetric boundary data. Does every homeomorphism of the circle extend to a harmonic
diffeomorphism of the hyperbolic disk onto itself?\footnote{In 2017,
Vladimir Markovi\'c informed the first author that Curtis T.~McMullen
had also raised this question.}
Our main result, Theorem~\ref{thm1}, gives an affirmative answer.
The extension is a homeomorphism of the closed disk.
No quasisymmetry assumption is needed.

How much freedom remains in the interior once the boundary
values are fixed? We may prescribe both the image of an
interior point and the full differential there. The differential
may be any similarity of hyperbolic scale greater than one
with the same orientation as the boundary map. For each
choice of these data there are continuum many extensions.
The lower bound on the scale is sharp for each fixed choice
of the boundary map, the two interior points and the angle
of the differential.

Our main result, Theorem~\ref{thm1}, shows that \emph{every
homeomorphism of the circle} extends to a homeomorphism of the
closed disk whose restriction to the open disk is a hyperbolic
harmonic diffeomorphism. No quasisymmetry assumption is needed.

Even after fixing the boundary homeomorphism, we may prescribe
the image of an interior point and the full differential there.
The differential may be any similarity of hyperbolic scale greater
than one with the same orientation as the boundary map. For each
choice of these data there are continuum many extensions. The
lower bound on the scale is sharp for each fixed choice of the
boundary map, the two interior points and the angle of the
differential.

Which continuous boundary traces are possible if we drop
injectivity on the circle? In Section~\ref{sec:weaktrace} we give
a complete answer. Every homeomorphism of the open disk onto
itself that extends continuously to the closed disk has a weakly
monotone trace of degree $\pm1$. Conversely, Theorem~\ref{thm:weaktrace}
realizes every such trace by a hyperbolic harmonic diffeomorphism.
Thus harmonicity imposes no further restriction on the continuous
boundary trace. Even when the trace collapses an arc to a point,
we retain the freedom to prescribe interior data and the
multiplicity of Theorem~\ref{thm1}.

In Section~\ref{sec:plateau} we give an affirmative answer to the
Plateau problem at infinity posed by Fern\'andez and Mira
\cite[\S4]{FM2007}. Every circle homeomorphism occurs as the
boundary trace of the hyperbolic Gauss map of an entire vertical
graph of constant mean curvature $1/2$ in $\HH^2\times\R$.

\subsection{The boundary correspondence}
Let $\D=\{z\in\C:|z|<1\}$, $\T=\partial\D$ and $\Db=\D\cup\T$.
We equip $\D$ with the metric of curvature $-1$ given by
\[
        g_{\HH}=\rho(z)^2|dz|^2,\qquad \rho(z)=\frac{2}{1-|z|^2}.
\]
A hyperbolic harmonic extension of a homeomorphism
$\varphi\colon\T\to\T$ is a continuous map $F\colon\Db\to\Db$
with $F|_{\T}=\varphi$ and $F(\D)\subset\D$ satisfying
\begin{equation}\label{eq1}
 F_{z\bar z}+\frac{2\overline F}{1-|F|^2}F_zF_{\bar z}=0
 \qquad\text{in }\D .
\end{equation}
The boundary limits are taken along arbitrary approaches.

In the Euclidean disk the Poisson integral gives the unique harmonic
extension. By the Rad\'o--Kneser--Choquet theorem
\cite{C1945,K1926,R1926} and Lewy's theorem \cite{L1936} it is a
diffeomorphism. See Duren \cite[Chapter~3]{D2004} for the classical
theory and Martin \cite{M2016} and Kalaj \cite{K2017} for extensions
to harmonic mappings between surfaces. In \eqref{eq1} the coefficient
of $F_zF_{\bar z}$ is singular at every prescribed boundary value.
Even the identity boundary map admits many harmonic extensions.

If $F(a)=b$ and $DF(a)$ is a similarity, its hyperbolic scale is
\[
 s_F(a)=\frac{\rho(b)}{\rho(a)}\norm{DF(a)}
       =\frac{1-|a|^2}{1-|b|^2}\norm{DF(a)},
\]
where $\norm{DF(a)}$ is the Euclidean operator norm.

\begin{maintheorem}\label{thm1}
Let $\varphi\colon\T\to\T$ be a homeomorphism. Fix $a,b\in\D$,
$c>1$ and $\theta\in\R$. There are continuum many homeomorphisms
$F\colon\Db\to\Db$ extending $\varphi$ whose restrictions to $\D$
are hyperbolic harmonic diffeomorphisms such that $F(a)=b$ and,
for every $v\in\C$,
\begin{equation}\label{jet}
 DF(a)v=c\,\frac{1-|b|^2}{1-|a|^2}\,e^{\ii\theta}
 \begin{cases}
 v,&\text{if $\varphi$ preserves orientation},\\
 \bar v,&\text{if $\varphi$ reverses orientation}.
 \end{cases}
\end{equation}
\end{maintheorem}

To see how much freedom this leaves, take $\varphi=\id$, $a=b=0$
and $\theta=\pi$. For every $c>1$ there are continuum many harmonic
diffeomorphisms $F$ satisfying
\[
       F|_{\T}=\id,\qquad F(0)=0,\qquad DF(0)=-cI,
\]
where $I$ is the identity on the tangent plane. Thus $F$ fixes the
boundary pointwise and fixes the origin, yet its differential at the
origin rotates every tangent vector through $\pi$ and multiplies its
length by $c$. This holds even for $c$ arbitrarily close to one.

To describe the endpoint, write $A_p(z)=(z-p)/(1-\bar p z)$ for
$p\in\D$. Let $O_\theta(z)=e^{\ii\theta}z$ if $\varphi$ preserves
orientation and $O_\theta(z)=e^{\ii\theta}\bar z$ otherwise. Put
\begin{equation}\label{endpointmap}
 I_{a,b,\theta}=A_b^{-1}\circ O_\theta\circ A_a .
\end{equation}

\begin{corollary}[Sharpness for fixed data]\label{cor1}
Fix $\varphi,a,b$ and $\theta$ as in Theorem~\ref{thm1}. The set of
all $c>0$ for which a hyperbolic harmonic diffeomorphism with trace
$\varphi$ satisfies $F(a)=b$ and \eqref{jet} is
\[
 \begin{cases}
 [1,\infty),&\text{if }\varphi=I_{a,b,\theta}|_{\T},\\
 (1,\infty),&\text{otherwise}.
 \end{cases}
\]
If $c=1$ is attained, the unique solution at that scale is
$I_{a,b,\theta}$.
\end{corollary}

For example, take $\varphi=\id$ on $\T$. If $a\ne b$, the scale
can be arbitrarily close to one for every prescribed angle, although
no isometry fixing the boundary pointwise can take $a$ to $b$.
If $a=b$, scale one is attained precisely when
$\theta\equiv0\pmod{2\pi}$, and then only by the identity.

\subsection{Boundary regularity and uniqueness}
Let $\varphi$ preserve orientation. Write
$\varphi(e^{\ii t})=e^{\ii\beta(t)}$, where
$\beta\colon\R\to\R$ is strictly increasing and
$\beta(t+2\pi)=\beta(t)+2\pi$. Quasisymmetry means that for some
$M\ge1$,
\[
 M^{-1}\le\frac{\beta(t+h)-\beta(t)}{\beta(t)-\beta(t-h)}
 \le M\qquad(t\in\R,\ 0<h\le\pi).
\]
An orientation-preserving homeomorphism of plane domains is
quasiconformal if it belongs locally to $W^{1,2}$ and satisfies
$|F_{\bar z}|\le k|F_z|$ almost everywhere for some $k<1$.
By the boundary correspondence theorem of Beurling and Ahlfors
\cite{BA1956,L1987}, a circle homeomorphism preserving orientation
has a quasiconformal extension precisely when it is quasisymmetric.
The conformally natural extension of Douady and Earle \cite{DE1986}
gives a diffeomorphism of the disk for arbitrary boundary data and
preserves quasiconformal extendibility.

The difference between the two classes of boundary data can be seen
in the following example. Set
\[
 \beta(0)=0,\qquad
 \beta(t)=\pi\exp(1/\pi-1/t),\qquad 0<t\le\pi,
\]
extend by oddness to $[-\pi,\pi]$, and then use the lift relation.
The ratio of the lengths of the images of the adjacent arcs
$[t,2t]$ and $[0,t]$ is $e^{1/(2t)}-1$ for $0<t\le\pi/2$.
It tends to infinity as $t\downarrow0$. Theorem~\ref{thm1} applies
to this homeomorphism for every choice of the interior data.

None of the extensions in this example can be quasiconformal.
For quasisymmetric data, at most one of the extensions in
Theorem~\ref{thm1} can be quasiconformal, by the uniqueness
theorem of Li and Tam \cite{LT1993a,LT1993b}. Earlier results
on existence in this class include the openness theorem of Tam
and Wan \cite{TW1995} in universal Teichm\"uller space and the
theorem of Markovi\'c \cite{M2002} for a class containing all
symmetric circle homeomorphisms.

Nonuniqueness for the identity boundary map already occurs in the
following family of Li and Tam \cite{LT1993b}. In the upper half-plane
with metric $|dw|/\im w$ consider
\[
 (x,y)\longmapsto(x,v(y)),\qquad
 v(y)=\frac{\sinh(\lambda y)}{\lambda},\qquad \lambda>0 .
\]
The harmonic map equation reduces to $vv''=(v')^2-1$.
These diffeomorphisms fix the ideal boundary pointwise and have
pointwise dilatation $\cosh(\lambda y)$. In particular none is
conformal at an interior point. See also Economakis \cite{E1993}
and Shi, Tam and Wan \cite[pp.~553--555]{STW1999}. For uniqueness
results based on the main inequality of Reich and Strebel, see
Markovi\'c and Mateljevi\'c \cite{MM1999}.

\subsection{Related existence results}
On compact manifolds the existence theorem of Eells and Sampson
\cite{ES1964} for targets of nonpositive curvature and the uniqueness
results of Hartman \cite{H1967} concern harmonic representatives of
homotopy classes. For negatively curved closed surfaces, Schoen and Yau
\cite{SY1978} and Sampson \cite{S1978} obtained diffeomorphic
representatives in the homotopy classes of diffeomorphisms. Rivet
\cite{R1999} studied laminations by hyperbolic surfaces. On the disk
all continuous self-maps are homotopic and even the identity has
infinite total hyperbolic energy.

For the Dirichlet problem at infinity, Li and Tam
\cite{LT1991,LT1993a,LT1993b} developed the heat flow approach and
proved existence and boundary regularity results, in particular
for $C^1$ data with nowhere vanishing energy density. Akutagawa
\cite{A1994} treated smooth circle diffeomorphisms independently.
Choi and Treibergs \cite{CT1988} obtained power-type boundary values
from Gauss maps of constant mean curvature surfaces. Li and Wang
\cite{LW1998} and Shi, Tam and Wan \cite{STW1999} studied singular
boundary data. The latter authors included one-sided power laws and
proved existence for nonconstant analytic maps of the circle into
a sphere. For smooth compact boundaries and approximately analytic
metrics see Kalaj \cite{K2015}.

Another formulation, due to Li and Wang \cite{LW1998}, asks for
a harmonic map within bounded distance of a given quasi-isometry.
Here a quasi-isometric embedding satisfies
\[
 L^{-1}d(x,y)-C\le d(f(x),f(y))\le Ld(x,y)+C
\]
for constants $L\ge1$ and $C\ge0$. It is a quasi-isometry if every
target point lies within a fixed distance of the image. Li and Wang
proved uniqueness for rank-one symmetric spaces. For real hyperbolic
spaces see Markovi\'c \cite{M2015} in dimension three and Lemm and
Markovi\'c \cite{LM2018} in dimensions at least three, and see
Hardt and Wolf \cite{HW1997} and Tam and Wan \cite{TW1998} for
deformation results. Benoist and Hulin established existence for
quasi-isometric embeddings between rank-one symmetric spaces
\cite{BH2017} and existence and uniqueness between pinched Hadamard
manifolds \cite{BH2021}. In dimension two they showed that a harmonic
quasi-isometry between pinched Hadamard surfaces is a quasiconformal
diffeomorphism \cite{BH2022}. They also treated convex cocompact
quotients \cite{BH2023}. To\v si\'c \cite{T2025} used conditions
involving harmonic measure. For metric targets see Sidler and Wenger
\cite{SW2021} and Riestenberg and Smillie \cite{RS2025}. Pankka and
Souto \cite{PS2017} proved harmonic extendibility for nonconstant
quasiregular self-maps of $\Sph^n$ when $n\ge2$.

\subsection{The Hopf differential}
For a smooth map $H$ into $\D$, the $(2,0)$-part of its pullback
metric is the Hopf differential
\begin{equation}\label{eq2}
 \Hopf(H)=\rho(H)^2H_z\overline{H_{\bar z}}\,dz^2 .
\end{equation}
It is holomorphic when $H$ is harmonic \cite{J1984}. Its zeros
are precisely the points of conformality of an orientation-preserving
harmonic diffeomorphism. Corollary~\ref{highorder} shows
that we may prescribe \eqref{jet} and still require the Hopf
differential to be the square of a holomorphic one-form on $\D$
vanishing to arbitrarily high order at $a$.

For the role of quadratic differentials in harmonic mapping theory
on closed surfaces see Wolf \cite{W1989,W1991} and Minsky \cite{M1992}.
On the disk, Wan \cite{W1992} constructed harmonic maps with prescribed
holomorphic Hopf differential $q\,dz^2$ and related quasiconformality
to the boundedness of $|q|/\rho^2$. Tam and Wan
\cite[Theorem~3.2]{TW1994} extended the existence result to
Cartan--Hadamard surfaces with curvature bounded below and positive
bottom of the spectrum. For the relation between the Hopf differential
and the image when the source is the complex plane, see Han, Tam,
Treibergs and Wan \cite{HTTW1995} and Au, Tam and Wan \cite{ATW2002}.
The scalar equation below becomes the sinh-Gordon equation in natural
coordinates. For constructions based on this equation see Fotiadis
and Daskaloyannis \cite{FD2022} and Polychrou, Papageorgiou, Fotiadis
and Daskaloyannis \cite{PPFD2024}. Dai and Li \cite{DL2024} studied
the geometry associated with bounded differentials of higher order.

A circle homeomorphism is of Weil--Petersson class if it has an
orientation-preserving quasiconformal extension whose Beltrami
coefficient belongs to $L^2(\D,\rho^2\dd x\dd y)$. Diaf, Markovi\'c
and Mesbah \cite{DMM2026} characterized this class by the corresponding
condition on the harmonic quasiconformal extension. Martin and Yao
\cite{MY2026} studied minimization of the antiholomorphic energy for
these data and obtained quasisymmetric existence by approximation.
For the analogous question for minimal Lagrangian extensions see
Diaf, Moriani, Sma\"i, Smith and Trebeschi \cite{DMSST2026}. Existence
and uniqueness of the quasiconformal minimal Lagrangian extension
are due to Bonsante and Schlenker \cite{BS2010}. Seppi \cite{S2019}
estimated its dilatation in terms of boundary cross-ratio distortion.

\subsection{The method of proof}

After normalization the boundary map $\psi$ preserves orientation
and we seek a harmonic diffeomorphism $F$ satisfying
\[
 F|_{\T}=\psi,\qquad F(0)=0,\qquad
 F_z(0)=ce^{\ii\theta},\qquad F_{\bar z}(0)=0.
\]
We start with the rotation $H(z)=e^{\ii\theta}z$. The main
difficulty is to change its boundary values by an arbitrary
amount while increasing the scale at zero as little as we
please. We explain first how a single change of boundary
values is made.

Suppose that we wish to replace the boundary values of a
harmonic diffeomorphism $H$ by $(H|_{\T})\circ\sigma$, where
$\sigma(e^{\ii t})=e^{\ii\beta(t)}$ and $\beta$ is an
increasing lift. Consider the radial projection
\begin{equation}\label{eq3}
             \Pi(w)=\frac{w}{\max\{1,|w|\}}.
\end{equation}
If $f$ maps $\D$ conformally onto a larger concentric disk
and fixes zero, then $\Pi\circ f$ induces only a rotation
on $\T$. By varying the shape of the image domain we can
prescribe the boundary argument of $f$ and hence the
boundary values of $\Pi\circ f$.

\begin{figure}[htbp]
\centering
\includegraphics[width=.96\linewidth]{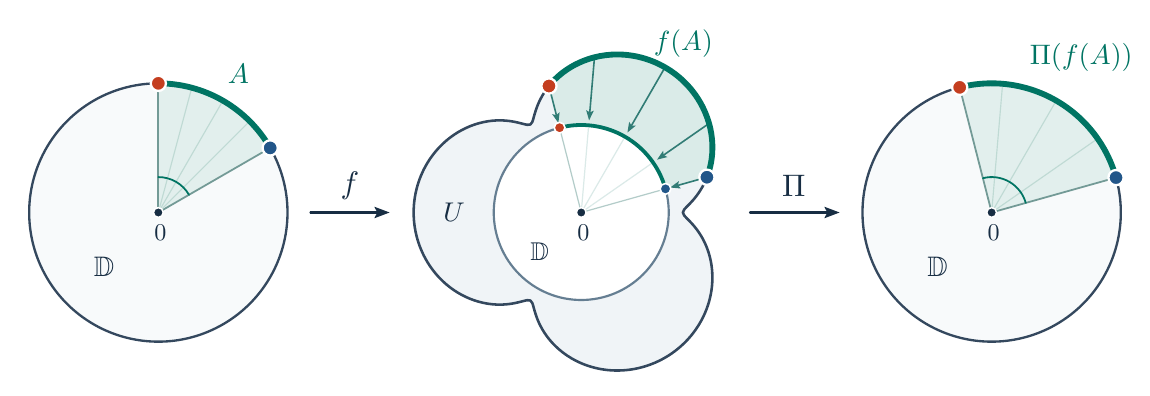}%
\caption{Radial projection of $f(A)$ onto $\T$. For the arc $A$
given by $\pi/6\le t\le\pi/2$, the boundary argument
$t-\tfrac14\sin(3t)$ increases the angular length from $\pi/3$
to $\pi/3+1/2$.}\label{fig:projection}
\end{figure}

For $f(z)=z\exp(2/5-z^3/4)$ in Figure~\ref{fig:projection},
$zf'(z)/f(z)=1-3z^3/4$ has positive real part on $\D$.
Thus $U=f(\D)$ is starlike, and $|f|\ge e^{3/20}$ on $\T$
gives $\Db\subset U$.

Write $\alpha(t)=\beta(t)-t$ and denote its mean over
a period by $\gamma_\sigma$. Since $\beta$ is increasing
and $\beta(t+2\pi)=\beta(t)+2\pi$, the measure
\[
             d\mu(t)=\frac{d\beta(t)}{2\pi}
\]
is a probability measure on $\T$. The idea is to use
this measure in the Herglotz representation for
starlike functions. Accordingly, we put
\[
 L_\sigma(z)=-2\int_\T
       \log(1-ze^{-\ii t})\dd\mu(t),
\]
where the logarithm vanishes at zero. As we show in
Section~\ref{sec4}, the imaginary part of $L_\sigma$
is the Poisson integral of $\alpha-\gamma_\sigma$.
Moreover, $\re L_\sigma\ge-2\log 2$, and
\[
 1+zL_\sigma'(z)
 =\int_\T\frac{1+ze^{-\ii t}}{1-ze^{-\ii t}}
             \dd\mu(t)
\]
has positive real part. Thus, setting
\[
 m=m(\sigma)=-\inf_{\D}\re L_\sigma,\qquad
 u(z)=z\exp\{m+\ii\gamma_\sigma+L_\sigma(z)\},
\]
we obtain a starlike conformal mapping of $\D$.
As $r\uparrow1$, the argument of $u(re^{\ii t})$ tends
to $\beta(t)$ modulo $2\pi$. Moreover,
$|u(re^{\ii t})|\ge r$. Consequently $\Pi\circ u$ extends
continuously to $\Db$ with boundary values $\sigma$,
even though $u$ itself need not have finite boundary
values everywhere.

To apply Proposition~\ref{prop1} we need a starlike domain
with smooth boundary containing $\Db$ in its interior.
We therefore replace $L_\sigma$ by its Fej\'er means $L_N$
and consider the entire functions
\[
 u_N(z)=z\exp\{m+N^{-1}+\ii\gamma_\sigma+L_N(z)\}.
\]
The positivity of the Fej\'er kernel gives $\re L_N\ge-m$.
Thus the additional term $N^{-1}$ ensures that
$|u_N(z)|\ge e^{1/N}>1$ on $\T$.

There remains a useful freedom in this construction.
Multiplication of $u_N$ by a positive constant greater
than or equal to one does not change its boundary
argument. Accordingly, for $s\ge m$ we put
\[
       f_N=e^{s-m}u_N,\qquad U_N=f_N(\D).
\]
Each $f_N$ is univalent on a neighborhood of $\Db$, and
$U_N$ is a starlike domain satisfying the hypotheses of
Proposition~\ref{prop1}. We have
\[
 f_N\longrightarrow e^{s-m}u
 \quad\text{locally uniformly in }\D,
\]
whereas
\[
 \Pi\circ f_N\longrightarrow K_{\sigma,s}
 \quad\text{uniformly on }\Db.
\]
All the maps $K_{\sigma,s}$ have the same boundary values
$\sigma$, while
\[
       f_N'(0)=e^{s+1/N+\ii\gamma_\sigma}.
\]
In particular, when $\gamma_\sigma=0$, the parameter $s$
allows us to vary the scale at zero without changing the
argument of the derivative.

We next explain how the Hopf differential enters the
construction. The idea comes from an example of
Markovi\'c \cite[\S1.2]{M2015}. Suppose that $H$ belongs
to the class $\cH$ introduced in Section~\ref{sec3}, so that
\[
       \Hopf(H)=(P')^2dz^2,
       \qquad P(0)=P'(0)=0,
\]
where $P$ is entire. For the initial rotation we simply
take $P=0$.

Fix $N$. On the domain $U_N$ put
\[
                Q_n(w)=P(w)+n^2w^n.
\]
By Lemma~\ref{lem1} there is a harmonic diffeomorphism
$G_n$ of $U_N$ onto $\D$ with
\[
       \Hopf(G_n)=(Q_n')^2dw^2,
\]
normalized by $G_n(0)=0$ and $(G_n)_w(0)/H_z(0)>0$.

The perturbation $n^2w^n$ tends to zero, together with
all its derivatives, on compact subsets of $\D$.
On the other hand, along the rays $\arg w=k\pi/n$
it is real and has absolute value at least $n^2$
for $|w|\ge1$. The estimates along these rays allow us
to control the images of the portions of $U_N$ lying
outside the unit disk. Proposition~\ref{prop1} gives
\[
 G_n\longrightarrow H\circ\Pi
 \quad\text{uniformly on }\overline{U_N},
\]
as well as smooth convergence to $H$ on compact subsets
of $\D$.

We now return to the unit disk by setting
\[
                  T_{N,n}=G_n\circ f_N.
\]
These are harmonic diffeomorphisms of $\D$ onto itself,
and their Hopf differentials are given explicitly by
\[
 \Hopf(T_{N,n})
 =\left[
 \big(P'(f_N(z))+n^3f_N(z)^{n-1}\big)f_N'(z)
 \right]^2dz^2.
\]
This formula shows how the prescribed boundary data
enter the Hopf differential through the conformal
mapping $f_N$. Furthermore, $Q_n\circ f_N$ is entire
and vanishes together with its derivative at zero.
The construction can therefore be repeated.

For fixed $N$ we first let $n\to\infty$. Then
\[
 T_{N,n}\longrightarrow H\circ\Pi\circ f_N
 \quad\text{uniformly on }\Db
\]
and the convergence is smooth near zero. Choosing
$n=n(N)$ sufficiently large and then letting $N\to\infty$,
we obtain, when $\gamma_\sigma=0$,
\[
 T_{N,n(N)}\longrightarrow H\circ K_{\sigma,s},
 \qquad
 (T_{N,n(N)})_z(0)\longrightarrow e^sH_z(0).
\]
Lemma~\ref{finiteapprox} extends this argument to any
finite composition of such changes of boundary values.

There is still an obstruction to prescribing a scale
arbitrarily close to one. For a single boundary
homeomorphism $\sigma$, the number $m(\sigma)$ may be
larger than $\log c$. In Section~\ref{sec5} we overcome
this difficulty by moving finitely many boundary points
in small steps. Lemma~\ref{interpolate} shows that the
individual changes can be chosen with mean displacement
zero and with the sum of their $m$-values arbitrarily
small. Starting with the rotation $R_\theta$, we thus
obtain harmonic diffeomorphisms $H_j$ such that
\[
 H_j|_{\T}\longrightarrow\psi,\qquad
 (H_j)_z(0)=e^{\ii\theta}h(H_j),\qquad h(H_j)\to1.
\]

For $H=H_j$ with $j$ sufficiently large, the remaining
boundary correction
\[
              \sigma_H=(H|_{\T})^{-1}\circ\psi
\]
is close to the identity. Lemma~\ref{three} factors
$\sigma_H$ exactly into three homeomorphisms admitting
lifts of mean displacement zero. The sum of their
$m$-values tends to zero, whereas
\[
             \log\frac{c}{h(H_j)}\longrightarrow\log c>0.
\]
We can therefore choose the three scale parameters so
that their sum is exactly $\log(c/h(H))$. This explains
why the construction works for every $c>1$.

The resulting maps $E_H$ have precisely the prescribed
boundary values and differential at zero. However, they
send an entire annulus to $\T$. The last step of the
proof removes this degeneracy.

In Section~\ref{sec6} we consider the uniform closure
of the maps $E_H$. In this complete metric space,
Lemma~\ref{approxfinal} implies that, for each $0<r<1$,
the maps taking $r\Db$ into $\D$ form a dense open set.
Baire's theorem gives a dense set of limits taking the
whole open disk into itself.

For each such limit we choose a sequence of harmonic
diffeomorphisms converging uniformly to it, with scales
tending to $c$ and with the prescribed argument of the
derivative. The images of every compact subdisk now
remain in a common compact subset of $\D$.
Lemma~\ref{lem3} yields local smooth convergence, so
that both harmonicity and the prescribed differential
pass to the limit. This argument requires no uniform
quasiconformal bound (compare Yao \cite{Y2016}).

Finally, we prove that the limiting maps are
diffeomorphisms. Their density, together with the
density of the maps collapsing an annulus, excludes
isolated points and leads to the multiplicity assertion.

When the trace collapses an arc, the boundary correction
$\sigma_H$ collapses the same arc and cannot converge uniformly
to the identity. To prove Theorem~\ref{thm:weaktrace}, we partition
the \emph{target} circle into short arcs and control the corresponding
sectors in the source disk. We outline this argument in
Section~\ref{sec:weaktrace} and give the construction in
Appendix~\ref{app:construction}.

For bounded Jordan domains with their intrinsic Poincar\'e metric,
Corollary~\ref{cor:jordan} gives the same existence and multiplicity
result. For a relatively compact Jordan domain in $\D$ with the
ambient hyperbolic metric, Proposition~\ref{prop:ambient} shows
that existence for every orientation-preserving boundary
homeomorphism forces geodesic convexity.

\section{Harmonic maps and the prescribed Hopf differential}\label{sec2}

Throughout the proof, distance without a subscript is Euclidean
and $d_{\HH}$ denotes hyperbolic distance. Norms of real differentials
are Euclidean operator norms unless the target metric is indicated.
For a simply connected proper plane domain $U$, let $\lambda_U$
denote its Poincar\'e density, normalized by
\[
       \lambda_U(f(z))|f'(z)|=\rho(z)
\]
for a conformal bijection $f\colon\D\to U$. In particular, if
$V=B(w_0,s)$, then
\begin{equation}\label{eq4}
       \lambda_V(w)=\frac{2s}{s^2-|w-w_0|^2},\qquad
       \Delta\log\lambda_V=\lambda_V^2,\qquad
       |\nabla\log\lambda_V|\le\lambda_V .
\end{equation}
Here $\Delta=4\partial_w\partial_{\bar w}$ and
$\partial_w=(\partial_x-\ii\partial_y)/2$ for $w=x+\ii y$.
For the Poincar\'e metric see \cite{L1987,P2016}.

The Dirichlet energy of a smooth map $G\colon U\to\D$ over a
relatively compact subdomain $V$ is
\[
  \frac12\int_V \rho(G)^2\big(|G_x|^2+|G_y|^2\big)\dd x\dd y .
\]
Harmonicity means stationarity under variations with compact
support. The Euler equation is \eqref{eq1}, with $w$ in place
of $z$. The energy is unchanged by conformal changes of the
source metric in dimension two \cite{J1984,SY1997}. In particular
$G\circ f$ is harmonic for a conformal change of variable $f$, and
\[
      \Hopf(G\circ f)=(q\circ f)(f')^2dz^2
           \quad\text{if }\Hopf(G)=q(w)\,dw^2.
\]

\subsection{The complex energy densities}

Write
\[
           A=\rho(G)|G_w|,\qquad B=\rho(G)|G_{\bar w}|.
\]
For a sense-preserving harmonic local diffeomorphism,
\begin{equation}\label{eq5}
   A>B,\qquad AB=|q|,\qquad
   \Delta\log A=A^2-B^2=A^2-\frac{|q|^2}{A^2}.
\end{equation}
These are the usual equations for the complex energy densities
\cite{J1984,W1992}. To check the normalization, put
$p(\zeta)=\partial_\zeta\log\rho(\zeta)$. Locally
$\partial_{\bar w}\log G_w=-2p(G)G_{\bar w}$. Differentiating
$\log A=\log\rho(G)+\re\log G_w$ and using this identity and its
conjugate gives
\[
   \partial_w\partial_{\bar w}\log A
   =p_{\bar\zeta}(G)(|G_w|^2-|G_{\bar w}|^2)
   =\tfrac14(A^2-B^2).
\]

\subsection{The sharp lower bound}

\begin{proposition}\label{rigidity}
Let $G\colon\D\to\D$ be an orientation-preserving hyperbolic
harmonic diffeomorphism onto $\D$. Then $\rho(G)|G_z|\ge\rho$
everywhere. Equality at one point implies that $G$ is an isometry.
\end{proposition}

\begin{proof}
Write $A=\rho(G)|G_z|$ and $B=\rho(G)|G_{\bar z}|$.
The metric $A^2|dz|^2$ is complete. Indeed, the hyperbolic length
of the image of a curve under $G$ is at most its length in the
metric $4A^2|dz|^2$, since $A+B\le2A$. Every curve leaving compact
sets has an image leaving compact sets, of infinite hyperbolic
length. By \eqref{eq5} the curvature of $A^2|dz|^2$ is
\[
       -A^{-2}\Delta\log A=-1+(B/A)^2\ge-1.
\]
Apply Yau's Schwarz lemma \cite{Yau1978} to the identity map from
this complete surface to $(\D,g_{\HH})$. It gives $A\ge\rho$.

Put $u=\log(A/\rho)$. By \eqref{eq5} and $\Delta\log\rho=\rho^2$,
\[
  (\Delta-V)u=-B^2,\qquad
  V=\rho^2\frac{e^{2u}-1}{u},\qquad V|_{\{u=0\}}=2\rho^2.
\]
Since $u\ge0$ and $V\ge0$, an interior zero forces $u\equiv0$
by the strong minimum principle. Hence $B\equiv0$ and $G$ is a
conformal automorphism of $\D$.
\end{proof}

\begin{proof}[Proof of Corollary~\ref{cor1}, assuming Theorem~\ref{thm1}]
Let $G=F$ if $\varphi$ preserves orientation and $G=\overline F$
otherwise. Since $DF(a)$ is a similarity, $G_{\bar z}(a)=0$ and
$|G_z(a)|=\norm{DF(a)}$. Proposition~\ref{rigidity} therefore gives
\[
 c=\frac{\rho(b)}{\rho(a)}\norm{DF(a)}
   =\frac{\rho(G(a))|G_z(a)|}{\rho(a)}\ge1.
\]
If $c=1$, the same proposition shows that $F$ is an isometry.
The isometry $A_b\circ F\circ A_a^{-1}$ fixes zero. Its differential
there is $O_\theta$, since $(A_a^{-1})'(0)=1-|a|^2$ and
$A_b'(b)=(1-|b|^2)^{-1}$. Every disk isometry fixing zero is of
the form $z\mapsto\lambda z$ or $z\mapsto\lambda\bar z$ with
$|\lambda|=1$, so it agrees with its differential at zero.
This proves $F=I_{a,b,\theta}$. Conversely, \eqref{endpointmap}
gives an isometry with value $b$ at $a$ and differential \eqref{jet}
for $c=1$. It has the prescribed trace exactly in the first case
of the corollary.

Theorem~\ref{thm1} supplies every $c>1$. To see sharpness even
when equality is impossible, keep $\varphi,a,b,\theta$ fixed and
take $c_j=1+1/j$. The resulting maps $F_j$ all have trace $\varphi$,
all take $a$ to $b$, and satisfy
\[
 DF_j(a)=\left(1+\frac1j\right)DI_{a,b,\theta}(a),\qquad
 \norm{DF_j(a)}\downarrow\frac{1-|b|^2}{1-|a|^2}.
\]
Thus the Euclidean lower bound is the infimum for each choice of
the data, even when the boundary values exclude the extremal isometry.
\end{proof}

\subsection{Realization of a prescribed Hopf differential}
We need the following special case of the prescribed differential
theorem of Wan \cite{W1992} and Tam and Wan \cite{TW1994}. We
include a proof to specify the completeness and surjectivity
properties used in the distance estimates.

\begin{lemma}\label{lem1}
Let $U=f(\D)$ contain $0$, where $f$ is holomorphic and one-to-one
on a neighborhood of $\Db$. Suppose that $Q$ is holomorphic on
a neighborhood of $\overline U$. There is a sense-preserving
harmonic diffeomorphism $G$ of $U$ onto $\D$ which extends to a
homeomorphism of the closures and satisfies
\begin{equation}\label{eq6}
       \Hopf(G)=(Q')^2dw^2,\qquad A\ge\lambda_U .
\end{equation}
We may prescribe $G(0)=0$ and the argument of $G_w(0)$.
\end{lemma}

\begin{proof}
It suffices to work on $\D$ with $Q\circ f$ in place of $Q$.
The transformation rules for the differential and the Poincar\'e
density then give \eqref{eq6} on $U$. After returning to $U$,
postcompose with a target isometry to prescribe the value and
the argument of the derivative at zero.

Assume $U=\D$ and put $M=\sup_{\D}|Q'|$. We first solve
\[
       \Delta u=S(w,u),\qquad S(w,t)=e^{2t}-|Q'(w)|^4 e^{-2t}
\]
with $\log\rho\le u\le\log(\rho+M)$. Indeed,
$\ell=\log\rho$ satisfies $\Delta\ell\ge S(w,\ell)$.
For $v=\log(\rho+M)$, \eqref{eq4} gives
\begin{align*}
 \Delta v
 &=\frac{\rho}{\rho+M}\rho^2+
          \frac{M\rho}{(\rho+M)^2}|\nabla\log\rho|^2\\
 &\le \rho^2
 \le(\rho+M)^2-\frac{M^4}{(\rho+M)^2}\le S(w,v).
\end{align*}
On $r\D$, $0<r<1$, take $u_0=\ell$ and solve successively
\[
  (-\Delta+C)u_{j+1}=Cu_j-S(w,u_j),\qquad
                 u_{j+1}|_{r\T}=\ell|_{r\T},
\]
where $C$ is larger than the supremum of $\partial_t S(w,t)$
for $|w|\le r$ and $\ell(w)\le t\le v(w)$. The comparison
principle gives $\ell\le u_j\le u_{j+1}\le v$. On compact
subdisks the right-hand sides are bounded for this fixed $r$.
Interior $W^{2,p}$ estimates, followed by Schauder estimates,
give a solution on $r\D$ as $j\to\infty$. Since the two barriers are independent of $r$, the same
interior estimates hold uniformly on each fixed compact subdisk
as $r\uparrow1$. Exhaustion gives the required smooth
solution. For the elliptic estimates and comparison principles
we use \cite{GT2001}.

Set $A=e^u$ and $B=|Q'|^2e^{-u}$. If $Q$ is constant take
$A=\rho$ and $B=0$. Otherwise, away from the zeros of $Q'$,
\[
 s=u-\log|Q'|,\qquad
 \Delta s=|Q'|^2(e^{2s}-e^{-2s}).
\]
The function $s$ tends to $+\infty$ at each zero and uniformly
as $|w|\to1$. A negative interior minimum is impossible. The
strong minimum principle applied to $\Delta s-c(w)s=0$, where
$c=2|Q'|^2\sinh(2s)/s$ with its continuous value at $s=0$,
gives $s>0$. Thus $A>B$ everywhere.

Consider the smooth Riemannian metric
\begin{equation}\label{eq8}
       g=(A-B)^2|dw|^2+4\big(d(\re Q)\big)^2 .
\end{equation}
Since $B/A\le M^2/\rho^2\to0$ at the boundary and $B/A<1$
in $\D$, we have $\sup_{\D} B/A<1$. Hence $g\ge c_0\rho^2|dw|^2$
for some $c_0>0$ and $g$ is complete. In a coordinate
$x+\ii y=Q(w)$ about a point where $Q'\ne0$,
\[
    g=4\cosh^2s\dd x^2+4\sinh^2s\dd y^2,\qquad
    s_{xx}+s_{yy}=4\cosh s\sinh s .
\]
The curvature of $E^2dx^2+L^2dy^2$ is
$-((L_x/E)_x+(E_y/L)_y)/(EL)$. Here this gives
$K_g=-(s_{xx}+s_{yy})/(4\cosh s\sinh s)=-1$.
The equality extends across the isolated zeros by smoothness of
\eqref{eq8}. It is immediate for constant $Q$.

By the classification of complete simply connected space forms
\cite{P2016}, there is a sense-preserving isometry $G$ of
$(\D,g)$ onto $(\D,g_{\HH})$. Expanding \eqref{eq8}, we get
\[
     g=(A^2+B^2)|dw|^2+2\re\big((Q')^2dw^2\big).
\]
Comparison with $G^*g_{\HH}$, using orientation, identifies $A,B$
with $\rho(G)|G_w|,\rho(G)|G_{\bar w}|$ and gives the required
Hopf differential. Holomorphicity of its coefficient implies
harmonicity here. In fact, writing
\[
 \tau=G_{w\bar w}+\frac{2\overline G}{1-|G|^2}G_wG_{\bar w},
\]
one has
\[
 0=\partial_{\bar w}\big(\rho(G)^2G_w\overline{G_{\bar w}}\big)
   =\rho(G)^2\big(\overline{G_{\bar w}}\,\tau+G_w\overline\tau\big).
\]
Since $|G_w|>|G_{\bar w}|$, it follows that $\tau=0$.
Finally, $\sup B/A<1$ gives quasiconformality. The boundary
extension theorem on $\D$ \cite{L1987} and the homeomorphic
extension of $f$ give the assertion about the closures.
\end{proof}

\subsection{Local estimates}

\begin{lemma}\label{lem2}
Let $G$ be a sense-preserving harmonic diffeomorphism of $U$
onto $\D$, where $0\in U$, $G(0)=0$, and
$\Hopf(G)=(Q')^2dw^2$ as in \eqref{eq2}, with $Q$ holomorphic
on $U$ and $Q(0)=0$.
Put $D_G(w)=d_{\HH}(0,G(w))$. For each disk $V\Subset U$ we have
\begin{equation}\label{eq9}
              A(w)\le\lambda_V(w)+\sup_V|Q'|,\qquad w\in V.
\end{equation}
Moreover,
\begin{align}
    D_G(w)&\ge 2|\re Q(w)|, \label{eq10}\\
    D_G(w)&\ge\inf_{\gamma}\int_\gamma(A-B)|d\zeta|,\label{eq11}\\
    \norm{DG(w)}&\le4A(w)e^{-D_G(w)},\label{eq12}
\end{align}
where $\gamma$ ranges over piecewise smooth curves in $U$ from
$0$ to $w$.
\end{lemma}

\begin{proof}
Set $W=\lambda_V+\sup_V|Q'|$. The upper barrier calculation in
Lemma~\ref{lem1} gives $\Delta\log W\le W^2-|Q'|^4/W^2$.
Since $A$ is bounded on $\overline V$ and $W$ tends to infinity
at the boundary, any positive maximum of $\log(A/W)$ occurs
in $V$. At such a point \eqref{eq5} gives
$\Delta\log(A/W)>0$, a contradiction. This proves \eqref{eq9}.

The pullback formula is
\begin{equation}\label{eq13}
   G^*g_{\HH}=(A-B)^2|dw|^2+4\big(d(\re Q)\big)^2 .
\end{equation}
In particular, the length of $G\circ\gamma$ is at least
$2\int_\gamma|d(\re Q)|$ and at least $\int_\gamma(A-B)|d\zeta|$.
The geodesic from $0$ to $G(w)$ lifts under $G^{-1}$ to such a
curve. This proves \eqref{eq10} and \eqref{eq11}. Since
$\rho(G)=1+\cosh D_G$, the identity
$\norm{DG}=(A+B)/\rho(G)$ gives \eqref{eq12}.
\end{proof}

\begin{remark}\label{rem1}
If $a\Db\subset U$ and $A-B\ge m(|w|)$ on $a\Db$ for a
nonnegative continuous function $m$ on $[0,a]$, then
\[
          D_G(w)\ge\int_0^{\min\{|w|,a\}}m(t)\dd t .
\]
Indeed, stop a curve in \eqref{eq11} when it first reaches
radius $\min\{|w|,a\}$ and use $|(|\gamma|)'|\le |\gamma'|$ almost everywhere along
that part of the curve. In Section~\ref{sec3} we will also use this estimate
for points outside $a\Db$.
\end{remark}

For the distance equation in polar coordinates see
Han \cite[formula~(6.1)]{H1996}.

\begin{lemma}\label{lem3}
Let $G_j$ be harmonic mappings of a plane domain $U$ into the
hyperbolic disk. Suppose that for every compact set $K\subset U$
there is a compact set $L\subset\D$ containing $G_j(K)$ for
all $j$. Then $(G_j)$ is relatively compact in $C^\infty_{\mathrm{loc}}(U)$.
\end{lemma}

\begin{proof}
For every disk $B(a,2r)\Subset U$, the images
$G_j(B(a,2r))$ lie in a common hyperbolic ball.
Cheng's gradient estimate \cite{C1980} therefore gives a uniform
bound for the first derivatives of $G_j$ on $B(a,r)$.
See also \cite[Lemma~3.4 and the proof of Theorem~1.1]{BH2021}.
It follows from \eqref{eq1} that $\Delta G_j$ is
locally uniformly bounded. Interior $W^{2,p}$ estimates
with $p>2$, followed by the Sobolev embedding theorem
and successive applications of the Schauder estimates
\cite{GT2001}, give locally uniform $C^{k,\alpha}$
bounds for every $k\ge1$ and some $\alpha>0$.
The conclusion follows from the Arzel\`a--Ascoli
theorem and a diagonal argument.
\end{proof}

\section{Approximation on a starlike domain}\label{sec3}

Let $\cH$ denote the family of sense-preserving homeomorphisms
$H\colon\Db\to\Db$ fixing $0$ whose restrictions to $\D$ are
harmonic diffeomorphisms satisfying
\begin{equation}\label{eq15}
     \Hopf(H)=(P')^2dz^2,\qquad
     P(0)=P'(0)=0,\qquad \rho(H)|H_z|\ge\rho
\end{equation}
for some entire function $P$. The identity belongs to $\cH$.
We take $P$ entire so that the same function can be used on
larger domains. The condition $P'(0)=0$ gives $H_{\bar z}(0)=0$.
More generally every rotation belongs to $\cH$.

A domain containing $0$ is starlike with respect to $0$ if it
contains the segment from $0$ to each of its points. In this
section $U$ is a fixed bounded domain of the form
\begin{equation}\label{eq16}
        U=\{re^{\ii t}:0\le r<R(t)\},\qquad
        R\in C^1(\R/2\pi\mathbb Z),\qquad \min R>1 .
\end{equation}
We assume also that $U=f(\D)$ as in Lemma~\ref{lem1}. Both
conditions will hold for the domains constructed in
Section~\ref{sec4}.

\begin{proposition}\label{prop1}
Suppose that $H\in\cH$ and let $P$ be as in \eqref{eq15}. Put
\begin{equation}\label{eq17}
            Q_n(w)=P(w)+n^2 w^n,\qquad n\ge2.
\end{equation}
Let $G_n\colon U\to\D$ be as in Lemma~\ref{lem1} for $Q_n$,
with $G_n(0)=0$ and $(G_n)_w(0)/H_z(0)>0$. Then
\begin{equation}\label{eq18}
         \lim_{n\to\infty}
         \max_{w\in\overline U}|G_n(w)-H(\Pi(w))|=0 .
\end{equation}
Moreover $G_n\to H$ in $C^\infty_{\mathrm{loc}}(\D)$. In particular,
$(G_n)_w(0)\to H_z(0)$.
\end{proposition}

\begin{proof}
Write $A_n=\rho(G_n)|(G_n)_w|$, $B_n=\rho(G_n)|(G_n)_{\bar w}|$
and $D_n(w)=d_{\HH}(0,G_n(w))$. The constants below may depend on
$P$ and $U$. They are independent of $n$ and of the rays used in
the proof. All estimates involving $n$ are for sufficiently large
$n$.

\medskip
\noindent\emph{Convergence on compact subsets of $\D$.}
On the circle $|w|=1$, which lies in $U$, we have
\[
      A_n\ge \sqrt{A_nB_n}=|Q_n'|\ge n^3-\sup_{\overline U}|P'|.
\]
Set $L_n=1+n^{-2}$ and $\lambda_n(r)=2L_n/(L_n^2-r^2)$.
Since $\lambda_n(1)\le 2n^2$, we have $A_n\ge\lambda_n$ on
$\T$. Now $\Delta\log A_n\le A_n^2$ and
$\Delta\log\lambda_n=\lambda_n^2$. At a positive interior
maximum of $\log(\lambda_n/A_n)$ its Laplacian would be strictly
positive. Consequently
\begin{equation}\label{eq19}
            A_n(w)\ge\lambda_n(|w|),\qquad |w|\le1.
\end{equation}
This lower bound involves the unit disk even though the domain
of $G_n$ is $U$.

Since $Q_n'\to P'$ locally uniformly in $\D$, \eqref{eq9} bounds
$A_n$ on each compact subdisk. Integration of $A_n+B_n\le2A_n$
along radii bounds $D_n$ on the same subdisk. By Lemma~\ref{lem3}
we can pass to a subsequence converging smoothly on compact
subsets to a harmonic map $G_*\colon\D\to\D$. Denote the
corresponding densities by $A_*,B_*$. In \eqref{eq9} first fix
$V=s\D$, $s<1$, and pass to the limit in $n$. Then let
$s\uparrow1$. In view of \eqref{eq19},
\[
          \rho\le A_*\le\rho+\sup_\D|P'|.
\]
The same bounds hold for $A_H=\rho(H)|H_z|$ by \eqref{eq15}
and \eqref{eq9}. Put $M=\sup_\D |P'|$ and $u=\log(A_*/A_H)$.
Then
\[
   |u(w)|\le\log\left(1+\frac{M}{\rho(w)}\right)
            \longrightarrow0\qquad (|w|\to1).
\]
Since $A_*>0$, we may pass to the limit in \eqref{eq5}.
Subtracting the equation for $A_H$ gives
\[
   \Delta u=(A_*^2-A_H^2)
       \left(1+\frac{|P'|^4}{A_*^2 A_H^2}\right).
\]
A positive maximum or a negative minimum of $u$ would occur in
$\D$ and contradict this identity. Thus $A_*=A_H$ and
$B_*=|P'|^2/A_*=B_H<A_H$.

The Hopf differential of $G_*$ equals that of $H$. Formula
\eqref{eq13} now shows that $G_*\circ H^{-1}$ is an orientation-preserving
local isometry of the hyperbolic disk. It fixes $0$
and its differential there is the identity, since the two
antiholomorphic derivatives vanish at $0$ and the holomorphic
derivatives have the same modulus and argument. It fixes every
geodesic issued from $0$, by uniqueness for the geodesic
equation. Thus $G_*=H$. Since every subsequence admits a further
subsequence with this same limit, the full sequence converges to
$H$ in $C^\infty_{\mathrm{loc}}(\D)$.

\medskip
\noindent\emph{An expanding family of subdisks.}
Put
\[
     a_n=1-\frac{10\log n}{n},\qquad
     b_n=1-\frac{5\log n}{n}.
\]
As $n^3 b_n^{n-1}\to0$, we have $|Q_n'|\le C$ on $b_n\Db$.
For $r=|w|\le a_n$ use \eqref{eq9} with $V=b_n\D$ and
$b_n-r\ge(1-r)/2$ to obtain
\begin{equation}\label{eq20}
                  A_n(w)\le C/(1-r).
\end{equation}
By \eqref{eq19}, on the same subdisk
\[
       A_n-B_n=A_n-\frac{|Q_n'|^2}{A_n}
                 \ge\big(\lambda_n-C^2/\lambda_n\big)_+,
\]
where $x_+=\max\{x,0\}$. Remark~\ref{rem1} gives, for all
$w\in U$ and $s=\min\{|w|,a_n\}$,
\begin{equation}\label{eq21}
 D_n(w)\ge\log\frac{L_n+s}{L_n-s}-C
           \ge\log\frac1{1-s}-C' .
\end{equation}
Indeed,
\[
 \int_0^s\lambda_n(t)\dd t=\log\frac{L_n+s}{L_n-s},\qquad
 \int_0^s\frac{\dd t}{\lambda_n(t)}\le\frac{L_n}{2},\qquad
 L_n-s\le 2(1-s).
\]
The last inequality uses $L_n-1\le 1-a_n\le 1-s$.
It follows from \eqref{eq12}, \eqref{eq20}
and \eqref{eq21} that $\norm{DG_n}\le C$ on $a_n\Db$.
For $0<s_0\le r\le a_n$ and $\zeta\in\T$,
\[
 |G_n(r\zeta)-H(r\zeta)|
 \le C(1-s_0)+|G_n(s_0\zeta)-H(s_0\zeta)|+\omega_H(1-s_0),
\]
where $\omega_H$ is the modulus of continuity on $\Db$.
Letting $n\to\infty$ and then $s_0\uparrow1$ gives
\begin{equation}\label{eq22}
        \max_{|w|\le a_n}|G_n(w)-H(w)|\longrightarrow0 .
\end{equation}

\medskip
\noindent\emph{Estimates on the rays.}
Write $\theta_k=k\pi/n$, $\zeta_k=e^{\ii\theta_k}$ and
$R_k=R(\theta_k)$ for $0\le k\le 2n$. Since $\zeta_k^n=(-1)^k$, the
lower bound \eqref{eq10} of Lemma~\ref{lem2} applied to
\eqref{eq17} gives
\begin{equation}\label{eq23}
      D_n(r\zeta_k)\ge2n^2r^n-2\sup_{\overline U}|P|,
                     \qquad 0\le r<R_k .
\end{equation}
We estimate the Euclidean length of the image of each segment
$a_n\le r<R_k$ by splitting it into the three intervals shown
in Figure~\ref{fig:rays}.

\begin{figure}[htbp]
\centering
\includegraphics[width=.98\linewidth]{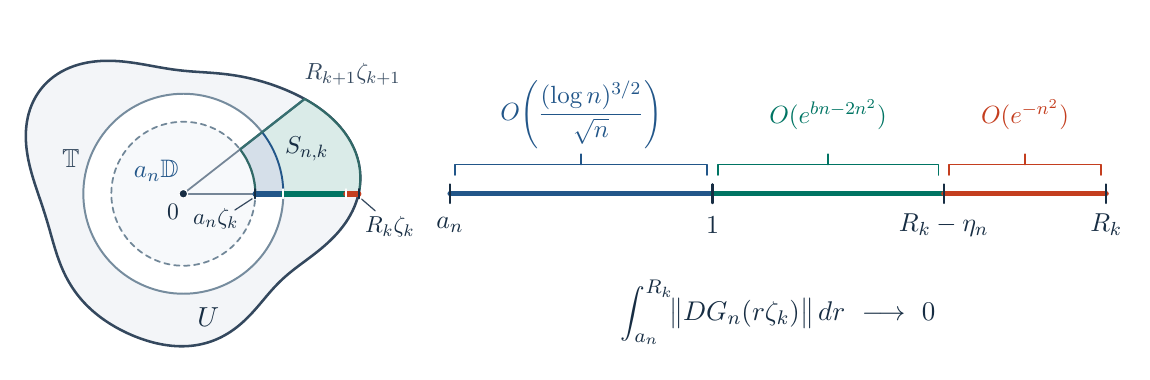}%
\caption{One sector $S_{n,k}$ and the three estimates for the
integral of $\norm{DG_n(r\zeta_k)}$ along its lower side.
The bounds are given by \eqref{eq26}, \eqref{eq27} and \eqref{eq29},
respectively. The angle and the last interval of length $\eta_n$
are enlarged for clarity.}\label{fig:rays}
\end{figure}

Let $\delta(w)=\dist(w,\partial U)$. For $w=re^{\ii t}\in U$
with $r\ge a_n\ge1/2$ there is a constant $c>0$ such that
\begin{equation}\label{eq24}
             c(R(t)-r)\le\delta(w)\le R(t)-r .
\end{equation}
For the first inequality take a closest boundary point
$R(s)e^{\ii s}$. Then $|R(s)-r|\le\delta(w)$ and
$|e^{\ii s}-e^{\ii t}|\le2\delta(w)/r$. Use the Lipschitz
bound for $R$ on the circle. The second inequality follows
by taking the boundary point on the same ray.

Take $h=\min\{1/n,\delta(w)/2\}$, so that
$V=B(w,h)\Subset U$. By \eqref{eq4} and \eqref{eq9},
\[
 A_n(w)\le\frac2h+\sup_{\overline U}|P'|+n^3(r+h)^{n-1}.
\]
Here $2/h\le 2n+4/\delta(w)$, and for $r\ge a_n\ge1/2$,
\[
   (r+h)^{n-1}\le r^{n-1}\exp((n-1)h/r)\le e^2r^{n-1}.
\]
We obtain the bound
\begin{equation}\label{eq25}
       A_n(w)\le C\big(n+\delta(w)^{-1}+n^3r^{n-1}\big),
                      \qquad r\ge a_n .
\end{equation}
On $a_n\le r\le1$ we have $\delta(w)\ge\min R-1$. Averaging the
lower bounds \eqref{eq21} and \eqref{eq23} gives
\[
      e^{-D_n(r\zeta_k)}
        \le C\sqrt{\frac{\log n}{n}}\exp(-n^2r^n).
\]
By \eqref{eq12} and \eqref{eq25},
\begin{align}
 \int_{a_n}^1\norm{DG_n(r\zeta_k)}\dd r
 &\le C\sqrt{\frac{\log n}{n}}\int_{a_n}^1
               (n+n^3r^{n-1})e^{-n^2r^n}\dd r\notag\\
 &\le C\sqrt{\frac{\log n}{n}}\,(10\log n+1)
      \longrightarrow0 .\label{eq26}
\end{align}
In the last estimate we used
$-(e^{-n^2r^n})'=n^3r^{n-1}e^{-n^2r^n}$.

Fix $b>\log(\max R)$ and let $\eta_n=e^{-bn}$.
Then $\eta_n\max_{\overline U}|Q_n'|\to0$ and
$R_k-\eta_n>1$ for all $k$ when $n$ is sufficiently large.
On $1\le r\le R_k-\eta_n$, \eqref{eq24} and \eqref{eq25}
give $A_n(r\zeta_k)\le Ce^{bn}$. Estimate \eqref{eq23} gives
$D_n(r\zeta_k)\ge2n^2-C$. Hence
\begin{equation}\label{eq27}
    \int_1^{R_k-\eta_n}\norm{DG_n(r\zeta_k)}\dd r
             \le Ce^{bn-2n^2}.
\end{equation}

It remains to estimate the last part of the segment. For the
domain $U$ we have $\lambda_U\ge c_0/\delta$. In fact $f$
is bi-Lipschitz on $\Db$, since the absolute value of its
divided difference extends to a positive continuous function
on $\Db\times\Db$. Thus $\delta(f(z))$ is comparable to
$1-|z|$ and we may use \eqref{eq4} and the formula for
$\lambda_U(f(z))$. By \eqref{eq6}, throughout the region
$\delta\le\eta_n$,
\[
     A_n\ge\frac{c_0}{\delta},\qquad
     \frac{B_n}{A_n}\le
       \left(\frac{\eta_n\sup_U|Q_n'|}{c_0}\right)^2=o(1).
\]
It follows that $A_n-B_n\ge c_1/\delta$ there with a fixed
$c_1>0$. Every curve from $0$ to $w$ with $\delta(w)<\eta_n$
has a last crossing of the level $\delta=\eta_n$. Parametrize the
remaining part $\gamma\colon[0,\ell]\to U$ by arclength.
Since $\delta$ is $1$-Lipschitz, $|(\delta\circ\gamma)'|\le1$
almost everywhere. Hence
\[
 \int_0^\ell\frac{\dd t}{\delta(\gamma(t))}
 \ge \left|\int_0^\ell
        \frac{(\delta\circ\gamma)'(t)}{\delta(\gamma(t))}\dd t\right|
 =\log\frac{\eta_n}{\delta(w)}.
\]
Taking the infimum over the original curves in \eqref{eq11} yields
\[
           D_n(w)\ge c_1\log\frac{\eta_n}{\delta(w)} .
\]

For $R_k-\eta_n\le r<R_k$ write $s=R_k-r$. Then
$cs\le\delta(r\zeta_k)\le s$. By \eqref{eq25},
$A_n(r\zeta_k)\le C/s$, since
$n+n^3(\max R)^{n-1}\le C/\eta_n$. Averaging the preceding logarithmic lower bound
for $D_n$ with \eqref{eq23} and using \eqref{eq12}, we obtain
\[
       \norm{DG_n(r\zeta_k)}
       \le\frac{Ce^{-n^2}}{s}
                  \left(\frac{s}{\eta_n}\right)^{c_1/2}.
\]
In particular,
\begin{equation}\label{eq29}
   \int_{R_k-\eta_n}^{R_k}\norm{DG_n(r\zeta_k)}\dd r
       \le Ce^{-n^2}\int_0^1 t^{c_1/2-1}\dd t
       =\frac{2C}{c_1}e^{-n^2}.
\end{equation}
Together with \eqref{eq22} and continuity at the endpoints,
\eqref{eq26}, \eqref{eq27} and \eqref{eq29} imply
\begin{equation}\label{eq30}
     \max_{0\le k<2n}\ \max_{a_n\le r\le R_k}
              |G_n(r\zeta_k)-H(\zeta_k)|\longrightarrow0.
\end{equation}

\medskip
\noindent\emph{Passage from the rays to the closed domain.}
The points $H(\zeta_k)$ form a net on $\T$ whose mesh tends
to zero by uniform continuity of $H|_{\T}$. By \eqref{eq30}
the same holds for $G_n(R_k\zeta_k)$. In particular the
maximum length of a complementary arc of the latter set tends
to zero. Otherwise the midpoint of an arc of length bounded
below would have distance bounded away from zero from the set.
The boundary homeomorphism $G_n|_{\partial U}$ maps each arc
between successive marked points onto a complementary arc.
Consequently
\[
      \max_t |G_n(R(t)e^{\ii t})-H(e^{\ii t})|\longrightarrow0 .
\]
This use of cyclic order rules out the longer arc even when
the two endpoint images are very close.

Consider the closed sectors
\[
 S_{n,k}=\{re^{\ii t}:a_n\le r\le R(t),\
                         \theta_k\le t\le\theta_{k+1}\}.
\]
On the inner arc of $S_{n,k}$, \eqref{eq22} bounds
$|G_n-H(\zeta_k)|$ by $o(1)+\omega_H(1-a_n+\pi/n)$.
On the outer arc use the preceding boundary estimate and continuity
of $H$. On the two radial sides use \eqref{eq30} and
$|\zeta_{k+1}-\zeta_k|\le\pi/n$. Thus the maximum on the boundary
of $S_{n,k}$ tends to zero uniformly in $k$.

Since $G_n$ is open, the distance from $G_n(w)$ to the fixed
point $H(\zeta_k)$ cannot have a local maximum in the interior
of the sector. For $w\in S_{n,k}$ we have
$|\Pi(w)-\zeta_k|\le 1-a_n+\pi/n$. Consequently,
\[
 \max_{w\in S_{n,k}} |G_n(w)-H(\Pi(w))|
 \le \max_{w\in\partial S_{n,k}}|G_n(w)-H(\zeta_k)|
        +\omega_H(1-a_n+\pi/n).
\]
The right-hand side tends to zero uniformly in $k$. Together
with \eqref{eq22}, this proves \eqref{eq18}.
\end{proof}

\section{The boundary argument and the scale at zero}\label{sec4}

\subsection{Starlike maps from boundary data}

A normalized starlike function $u$ has $u(0)=0$, $u'(0)=1$
and maps $\D$ conformally onto a domain starlike with respect
to $0$. Its logarithmic derivative $zu'(z)/u(z)$ has positive
real part. The Herglotz representation of this derivative, on
integration, gives an integral for $\log(u(z)/z)$
\cite{D1983}. We specify the measure in that integral and
choose the scale of the mapping so that radial projection
preserves its boundary argument.

Let $\beta$ be an increasing lift of an orientation-preserving
circle homeomorphism $\sigma$, so that
$\sigma(e^{\ii t})=e^{\ii\beta(t)}$ and
$\beta(t+2\pi)=\beta(t)+2\pi$. We call the $2\pi$-periodic
function $\alpha(t)=\beta(t)-t$ the \emph{angular displacement}
of $\beta$ and its average
\[
   \gamma(\beta)=\frac{1}{2\pi}\int_0^{2\pi}\alpha(t)\dd t
                =\frac{1}{2\pi}\int_0^{2\pi}(\beta(t)-t)\dd t
\]
the \emph{mean displacement} of $\beta$. Replacing $\beta$ by
$\beta+2\pi k$ adds $2\pi k$ to its mean displacement.

\begin{proposition}\label{prop2}
To each orientation-preserving homeomorphism $\sigma$ of $\T$
one can assign a continuous mapping $K_\sigma\colon\Db\to\Db$
with $K_\sigma(0)=0$ and $K_\sigma|_\T=\sigma$ such that
\begin{enumerate}
\item
there are entire functions $u_N$, one-to-one in a neighborhood
of $\Db$, with $u_N(0)=0$, for which $u_N(\D)$ satisfies
\eqref{eq16} and $\Pi\circ u_N\to K_\sigma$ uniformly on $\Db$,
\item
if $\sigma_j\to\id$ uniformly on $\T$, then
$K_{\sigma_j}\to\id$ uniformly on $\Db$.
\end{enumerate}
More precisely, if $\sigma$ admits a lift with angular displacement
$\alpha$ satisfying $\unorm{\alpha}\le\eps\le1/2$, $\eps>0$, then
\begin{equation}\label{eq31}
     \unorm{K_\sigma-\id}
       \le 3\eps+\frac{4\eps}{\pi}\log\frac{2}{\eps}.
\end{equation}
\end{proposition}

\begin{proof}
Fix a lift $\beta$ of $\sigma$ and let $\alpha$ be its angular
displacement. Write
\[
   d\ell(t)=\frac{dt}{2\pi},\qquad
   d\mu(t)=\frac{d\beta(t)}{2\pi},\qquad
   b=\gamma(\beta)=\int_\T\alpha\dd\ell .
\]
Here we identify $\R/2\pi\mathbb Z$ with $\T$. The
Lebesgue--Stieltjes measure $\mu$ is a probability measure
and every nonempty open arc has positive measure. For an
integrable function $h$ write
$\widehat h(k)=\int_\T h(t)e^{-\ii kt}\dd\ell(t)$ and set
$\widehat\mu(k)=\int_\T e^{-\ii kt}\dd\mu(t)$.
Stieltjes integration by parts gives
\begin{equation}\label{eq32}
             \ii k\widehat\alpha(k)=\widehat\mu(k),
                         \qquad k\ne0.
\end{equation}
This uses only bounded variation and periodicity of $\alpha$.
In particular we do not replace $d\beta$ by $\beta'(t)\dd t$.

Use the branch of the logarithm which vanishes at $z=0$ to set
\begin{equation}\label{eq33}
   L(z)=-2\int_\T\log(1-ze^{-\ii t})\dd\mu(t)
       =2\sum_{k=1}^\infty\frac{\widehat\mu(k)}k z^k .
\end{equation}
Both formulas define the same holomorphic function on $\D$
by uniform convergence of the logarithmic series on compact
subdisks. By \eqref{eq32}, for $0\le r<1$,
\begin{equation}\label{eq34}
   b+\im L(re^{\ii t})
       =\int_\T \frac{1-r^2}{|1-re^{\ii(t-s)}|^2}
                                  \alpha(s)\dd\ell(s).
\end{equation}
This is the Poisson integral of the continuous function
$\alpha$, hence converges uniformly to $\alpha$ as $r\uparrow1$.
We use the conventions for Poisson and Fej\'er means in
Katznelson \cite[Chapter~I]{K2004}.

Since $L(0)=0$ and $\re L\ge-2\log2$, we can put
\begin{equation}\label{eq35}
 m=-\inf_{\D}\re L\in[0,2\log2],\qquad
 u(z)=z\exp\{m+\ii b+L(z)\}.
\end{equation}
Using $u$ from \eqref{eq35} and the radial projection
\eqref{eq3}, define
\[
       K_\sigma(z)=
       \begin{cases}
         \Pi(u(z)),& |z|<1,\\
         \sigma(z),& |z|=1.
       \end{cases}
\]
Changing the lift adds a multiple of $2\pi$ to $b$ and leaves
the mapping unchanged. Since $m+\re L\ge0$, we have
\[
                  |z|\le |K_\sigma(z)|\le1 .
\]
The argument of $K_\sigma(re^{\ii t})$ for $r>0$ is
$t+b+\im L(re^{\ii t})$ modulo $2\pi$. This radial bound and the uniform convergence
in \eqref{eq34} give continuity up to the boundary. In particular, no finite boundary values of $\re L$ are needed.

For $N\ge1$ set
\begin{align}
   L_N(z)&=2\sum_{k=1}^N\left(1-\frac{k}{N+1}\right)
                                  \frac{\widehat\mu(k)}k z^k ,
                                  \notag\\
   u_N(z)&=z\exp\{m+N^{-1}+\ii b+L_N(z)\}. \label{eq39}
\end{align}
For each $r<1$, $\re L_N(re^{\ii t})$ is the
Fej\'er mean of
$\re L(re^{\ii t})$. Positivity of the Fej\'er kernel gives
$\re L_N\ge-m$ on $\D$, hence on $\Db$ by continuity of the
polynomial. Thus \eqref{eq39} gives $|u_N|\ge e^{1/N}$ on $\T$.
Writing
\[
          \mathcal F_N(t)=\frac1{N+1}
                 \left|\sum_{j=0}^N e^{\ii jt}\right|^2,
\]
we have
\begin{equation}\label{eq40}
   1+\re\big(e^{\ii t}L_N'(e^{\ii t})\big)
             =\int_\T\mathcal F_N(t-s)\dd\mu(s)>0 .
\end{equation}
The strict inequality follows from the full support of $\mu$.
The analytic function $1+zL_N'(z)=zu_N'(z)/u_N(z)$, with
the removable value at zero, has positive real part on $\Db$
by the minimum principle and hence on a slightly larger disk.
The radius of the latter disk may depend on $N$.

For completeness, on every concentric circle in that larger
disk the angular derivative of $\arg u_N(re^{\ii t})$ is
$\re(1+re^{\ii t}L_N'(re^{\ii t}))>0$. Its integral is $2\pi$.
The image circle is therefore a starlike Jordan curve.
The argument principle gives one preimage inside the circle
for each point in the bounded component and none for a point
in the unbounded component. Openness excludes an interior
preimage of a point on the curve. This proves univalence
on a neighborhood of $\Db$. In particular the boundary of
$U_N=u_N(\D)$ is a smooth radial graph by \eqref{eq40}.
Its radial function is at least $e^{1/N}$.

By \eqref{eq32}, $b+\im L_N(e^{\ii t})$ is the Fej\'er mean
of $\alpha$. Fej\'er's theorem and the maximum principle
give uniform convergence of $\im L_N$ to the continuous
extension of $\im L$ on $\Db$. On compact subdisks we also
have $L_N\to L$ uniformly. For $r_0\le |z|\le1$, $0<r_0<1$,
the moduli of $\Pi(u_N(z))$ and $K_\sigma(z)$ are between
$r_0$ and $1$. Their difference in modulus is at most $1-r_0$
and their argument difference tends to zero uniformly. Taking
$r_0$ close to $1$ and using convergence on $r_0\Db$ proves
the first assertion.

We prove \eqref{eq31}. Suppose $\unorm{\alpha}\le\eps\le1/2$
and set $s=1-\eps$, where $\eps>0$. For $z\in\D$, $r=|z|$,
the function $k_z(t)=-2\log|1-ze^{-\ii t}|$ has mean zero.
It is monotone on each of the two semicircles between its
extreme points when $r>0$. Its total variation is therefore
$4\log((1+r)/(1-r))$, also for $r=0$. Integration by parts
in \eqref{eq33} gives
\[
  |\re L(z)|=\left|-\frac{1}{2\pi}\int_0^{2\pi}
                     \alpha(t) k_z'(t)\dd t\right|
       \le\frac{2\eps}{\pi}\log\frac{1+r}{1-r}.
\]
In particular $|\re L|\le D_\eps=(2\eps/\pi)\log(2/\eps)$
on $s\Db$. To estimate $m$ we also need a lower bound up to
the unit circle. For $|w|<1$ the identity
\[
      |1-sw|^2-s|1-w|^2=(1-s)(1-s|w|^2)\ge0
\]
gives $k_z(t)\ge k_{sz}(t)+\log s$. Thus
$\re L(z)\ge\re L(sz)+\log s\ge-D_\eps-2\eps$ throughout
$\D$. In particular,
\begin{equation}\label{mbound}
 0\le m\le \frac{2\eps}{\pi}\log\frac{2}{\eps}+2\eps .
\end{equation}

For $r\le s$ put $p=m+\re L(z)$. Then $0\le p\le
2D_\eps+2\eps$ and
\[
   |K_\sigma(z)|-r=\min\{1,re^p\}-r\le 1-e^{-p}\le p .
\]
For $s<r\le1$ the left hand side is at most $\eps$. The
absolute angular displacement is at most $\eps$ by \eqref{eq34}.
The triangle inequality now gives \eqref{eq31}. Finally, if
$\sigma_j\to\id$ uniformly, the principal arguments of
$\sigma_j(e^{\ii t})e^{-\ii t}$ are continuous for all large
$j$ and tend uniformly to zero. This proves the second assertion.
\end{proof}

\subsection{A free scale parameter}

For a circle homeomorphism $\sigma$ preserving orientation, write
$m(\sigma)$ and $L_\sigma$ for the quantities in \eqref{eq35}
and \eqref{eq33}. For a chosen lift $\beta$ of $\sigma$, write
$\gamma_\sigma=\gamma(\beta)$.
For $s\ge m(\sigma)$ define
\begin{equation}\label{scaledK}
 K_{\sigma,s}(z)=
 \begin{cases}
 \Pi\big(z\exp\{s+\ii\gamma_\sigma+L_\sigma(z)\}\big),&z\in\D,\\
 \sigma(z),&z\in\T .
 \end{cases}
\end{equation}
The inequality $\re L_\sigma\ge-m(\sigma)$ gives
$|z\exp\{s+\ii\gamma_\sigma+L_\sigma(z)\}|\ge
e^{s-m(\sigma)}|z|$. In particular, for $s>m(\sigma)$ the map
$K_{\sigma,s}$ takes the annulus $e^{m(\sigma)-s}<|z|<1$ into $\T$.
For $d\ge1$ we have $\Pi(dw)=\Pi(d\Pi(w))$, whence
\begin{equation}\label{projectscale}
 K_{\sigma,s}=\Pi\big(e^{s-m(\sigma)}K_\sigma\big)
 \quad\text{on }\Db .
\end{equation}
This identity proves continuity both in $z$ and, in the uniform
norm, in $s$. It also shows that
\begin{equation}\label{nearid}
 \sigma_j\to\id,\qquad m(\sigma_j)\le s_j\to0
 \quad\Longrightarrow\quad K_{\sigma_j,s_j}\to\id
 \quad\text{uniformly on }\Db ,
\end{equation}
by Proposition~\ref{prop2}. Here and below convergence of boundary
maps is uniform on $\T$.

For $H\in\cH$ set $h(H)=|H_z(0)|$. If $\gamma(\beta)=0$, then
$K_{\sigma,s}'(0)=e^s>0$, so precomposition with $K_{\sigma,s}$
preserves the argument of $H_z(0)$.

\begin{lemma}\label{finiteapprox}
Let $H\in\cH$ and let $\sigma_1,\ldots,\sigma_l$ be orientation-preserving
circle homeomorphisms admitting lifts of mean displacement zero.
For $s_j\ge m(\sigma_j)$ put $K_j=K_{\sigma_j,s_j}$. There exist
$T_\nu\in\cH$ such that
\begin{align}
 T_\nu&\longrightarrow H\circ K_1\circ\cdots\circ K_l
         \quad\text{uniformly on }\Db,\label{finiteuniform}\\
 \frac{(T_\nu)_z(0)}{H_z(0)}&>0,\qquad
 \log h(T_\nu)\longrightarrow\log h(H)+\sum_{j=1}^l s_j .
 \label{finitescale}
\end{align}
\end{lemma}

\begin{proof}
Consider one factor and omit its index. Multiply the entire functions
$u_N$ of \eqref{eq39} by $d=e^{s-m(\sigma)}$ and denote the resulting
functions by $f_N$. Then $f_N'(0)=e^{s+1/N}>0$ and
$\Pi\circ f_N\to K_{\sigma,s}$ uniformly by \eqref{projectscale}.
The domain $U_N=f_N(\D)$ satisfies \eqref{eq16} and the univalence
assumption of Proposition~\ref{prop1}.

Fix $N$ and apply that proposition on $U_N$ to $H$ with the function
$P$ in \eqref{eq15}. Set $T_{N,n}=G_n\circ f_N$. The Hopf differential
of $T_{N,n}$ is $\big((Q_n\circ f_N)'\big)^2dz^2$. The function
$Q_n\circ f_N$ is entire and vanishes together with its first
derivative at zero. Also \eqref{eq6} gives
\[
 \rho(T_{N,n})|(T_{N,n})_z|
 \ge(\lambda_{U_N}\circ f_N)|f_N'|=\rho .
\]
Thus $T_{N,n}\in\cH$. The choice of $(G_n)_w(0)$ in
Proposition~\ref{prop1} gives the positive ratio in
\eqref{finitescale} for every $n$. As $n\to\infty$ with $N$ fixed,
\[
 T_{N,n}\to H\circ\Pi\circ f_N\quad\text{uniformly on }\Db,
 \qquad h(T_{N,n})\to h(H)e^{s+1/N}.
\]
The second limit uses smooth convergence near zero. Choose $n=n(N)$
so that the errors in the uniform norm and in the logarithm of the
central scale are both less than $1/N$. Letting $N\to\infty$ proves
the assertion for one factor.

For a finite list, apply this construction successively, starting
with $H$ and precomposing first by $K_1$, then by $K_2$, and so on.
At each step use the harmonic approximant just obtained in place of
the preceding map. Right composition by a map into $\Db$ cannot
increase the uniform error. The errors in the logarithms of the
scales also add. Taking each error less than $1/(l\nu)$ proves
\eqref{finiteuniform} and \eqref{finitescale}.
\end{proof}

\section{Changing the boundary values while fixing the angle}\label{sec5}

\subsection{Interpolation on the circle}
The factor $e^{m(\sigma)}$ in \eqref{eq35} is greater than one
unless $\sigma$ is a rotation. Indeed, if $m(\sigma)=0$, then
$\re L_\sigma\ge0$ and $L_\sigma(0)=0$, so $L_\sigma\equiv0$.
The following lemma explains why this restriction on a single
factor does not impose a larger lower bound in Theorem~\ref{thm1}.

\begin{lemma}\label{interpolate}
Let $\chi$ be an orientation-preserving circle homeomorphism.
Given $\eps,\eta>0$, there are smooth circle diffeomorphisms
$\sigma_1,\ldots,\sigma_J$ with increasing lifts of mean
displacement zero such that
\[
 \unorm{\sigma_J\circ\cdots\circ\sigma_1-\chi}<\eps,\qquad
 \sum_{k=1}^J m(\sigma_k)<\eta .
\]
\end{lemma}

\begin{proof}
Choose $x_1<\cdots<x_N<x_1+2\pi$ so that the successive image arcs
under $\chi$ have angular lengths less than $\eps$. Let $y_j$ be
the values of an increasing lift of $\chi$ at $x_j$. Adding a common
multiple of $2\pi$ to the $y_j$, we may arrange that
$v_j=y_j-x_j>0$ for every $j$. We move the nodes along
\[
 x_j(t)=x_j+t v_j,\qquad 0\le t\le1 .
\]
All cyclic gaps, including $x_1(t)+2\pi-x_N(t)$, are bounded away
from zero. Each is a convex combination of two positive gaps.

Recall that $v_j=x_j'(t)=y_j-x_j$ is the angular velocity
of the point $e^{\ii x_j(t)}$. For each $t\in[0,1]$, we seek
a holomorphic function $f_t$, defined in a neighborhood of
the closed unit disk, such that
\[
    f_t(0)=0,\qquad
    \im f_t(e^{\ii x_j(t)})=v_j,\qquad j=1,\ldots,N,
\]
and
\[
    \re f_t(z)>-\eta,\qquad z\in\Db.
\]
The interpolation conditions determine the motion of the
prescribed points, while the lower bound on the real part
will allow us to make the total increase in the logarithm
of the central scale arbitrarily small. For $0<\delta<1/2$ put $r=1-\delta$ and
$\xi_j(t)=\exp(\ii(x_j(t)-\delta))$. Set
\[
 P_{j,t}(z)=\frac{\xi_j(t)+rz}{\xi_j(t)-rz},\qquad
 M_{ij}(t)=\delta\,\im P_{j,t}(e^{\ii x_i(t)}).
\]
On the diagonal we have
\[
 M_{jj}(t)=\frac{2\delta r\sin\delta}
                  {(1-r)^2+2r(1-\cos\delta)}\longrightarrow1
                  \qquad(\delta\downarrow0).
\]
The off-diagonal entries are $O(\delta)$ uniformly in $t$ by
separation of the nodes. Thus $M(t)$ tends uniformly to the identity
matrix. With $v=(v_1,\ldots,v_N)^{\mathsf T}$, the entries of
$p(t)=M(t)^{-1}v$ are positive and uniformly bounded for all
sufficiently small $\delta$. Choose $\delta$ so that also
$\delta\sum_jp_j(t)<\eta$ for all $t$. The function
\[
 f_t(z)=\delta\sum_{j=1}^N p_j(t)\big(P_{j,t}(z)-1\big)
\]
vanishes at zero and satisfies
\begin{equation}\label{velocity}
 \im f_t(e^{\ii x_j(t)})=v_j,\qquad
 \re f_t(z)\ge-\delta\sum_{j=1}^N p_j(t)>-\eta \quad(z\in\D),
\end{equation}
since every $P_{j,t}$ has positive real part.

With $\delta$ fixed, the angular derivatives of $\im f_t$ on $\T$
are bounded uniformly in $t$. Take $J$ large enough that, for
$\tau=1/J$ and $t=(k-1)\tau$, $1\le k\le J$, the lifts
\[
       g_k(u)=u+\tau\im f_t(e^{\ii u})
\]
have positive derivative. Denote the corresponding circle maps
by $\sigma_k$. Each lift $g_k$ has mean displacement zero.
Indeed, since $f_t(0)=0$, the mean value property of $\im f_t$
gives
\[
  \gamma(g_k)=\frac{\tau}{2\pi}\int_0^{2\pi}\im f_t(e^{\ii u})\dd u
             =\tau\im f_t(0)=0.
\]
Equation~\eqref{eq34} and the normalization at zero give
$L_{\sigma_k}=\tau f_t$. It follows from \eqref{velocity} that
$m(\sigma_k)\le\tau\delta\sum_j p_j(t)<\tau\eta$.
The same equation shows that the $k$th lift takes $x_j(t)$
exactly to $x_j(t+\tau)$. Consequently $\sigma_J\circ\cdots\circ
\sigma_1$ agrees with $\chi$ at the nodes. Both maps take each
intervening arc onto the same target arc, of length less than
$\eps$. This gives the uniform estimate.
\end{proof}

\begin{corollary}\label{seed}
Let $\psi$ be an orientation-preserving circle homeomorphism and
$\theta\in\R$. There are $H_j\in\cH$ with
\[
 H_j|_{\T}\to\psi,\qquad (H_j)_z(0)=e^{\ii\theta}h(H_j),
 \qquad h(H_j)\to1 .
\]
\end{corollary}

\begin{proof}
Start with the rotation $R_\theta(z)=e^{\ii\theta}z\in\cH$.
Apply Lemma~\ref{interpolate} to $\chi=R_{-\theta}\circ\psi$ with
$\eps=\eta=1/j$. Use Lemma~\ref{finiteapprox} with $H=R_\theta$
and the factors in the order $\sigma_J,\ldots,\sigma_1$, taking
the parameter of each factor equal to its $m$-value. Choose an
approximant with both errors less than $1/j$. Its trace differs
from $\psi$ by less than $2/j$, its derivative has the prescribed
argument, and $0\le\log h(H_j)<2/j$ by \eqref{eq15}.
\end{proof}

\subsection{An exact factorization near the identity}

We next correct a small boundary error while keeping the angle
of the derivative fixed.
Write $d(\sigma)$ for the smallest value of $\unorm{g-\id}$ among
the lifts of $\sigma$. In particular, $d(\sigma_j)\to0$ whenever
$\sigma_j\to\id$. For $t\ge0$ put
\[
 M(t)=\sup_{d(\sigma)\le t}m(\sigma),\qquad
 \omega(t)=3M(8\sqrt t+t).
\]
Here $M(t)\le\log4$ by \eqref{eq35}, and \eqref{mbound} gives $M(t)\to0$ as
$t\downarrow0$. Thus $\omega(t)\to0$ as well.

\begin{lemma}\label{three}
Suppose $\sigma$ is an orientation-preserving circle homeomorphism
with $\eps=d(\sigma)\le1/256$. There exist orientation-preserving
circle homeomorphisms $\eta_1,\eta_2,\eta_3$ with lifts of mean
displacement zero such that
\begin{equation}\label{factor}
 \sigma=\eta_1\circ\eta_2\circ\eta_3,\qquad
 d(\eta_j)\le8\sqrt\eps+\eps,\qquad
 \sum_{j=1}^3m(\eta_j)\le\omega(\eps).
\end{equation}
\end{lemma}

\begin{proof}
For $\eps=0$ take three identity maps. Otherwise choose a lift $g$
with $\unorm{g-\id}=\eps$ and put $x=4\sqrt\eps\le1/4$. Consider
\[
 p_x(t)=t+x\cos t,\qquad q_y(t)=t+y\sin t,\qquad |y|\le x .
\]
Both lifts have mean displacement zero and positive derivative.
Their composition $f_y=p_x\circ q_y$ has mean displacement
\[
 \gamma(f_y)=\frac{x}{2\pi}\int_0^{2\pi}\cos(t+y\sin t)\dd t
             =-\frac{xy}{2}+R_y,\qquad |R_y|\le\frac{xy^2}{4},
\]
by Taylor's formula. For a diffeomorphic lift $f(t)=t+v(t)$,
a change of variable and periodicity give
\[
 \gamma(f^{-1})=-\frac1{2\pi}\int_0^{2\pi}v(t)(1+v'(t))\dd t
               =-\gamma(f).
\]
The Lipschitz constant of $f_y^{-1}$ is at most $(1-x)^{-2}<2$.
Consequently
\[
 \big|\gamma(f_y^{-1}\circ g)+\gamma(f_y)\big|\le2\eps.
\]
At $y=\pm x$, the values of $-\gamma(f_y)$ have opposite signs
and absolute value at least $(1/2-x/4)x^2>2\eps$. By continuity,
$\gamma(f_y^{-1}\circ g)=0$ for some $y\in[-x,x]$. Take the
circle maps induced by $p_x,q_y,f_y^{-1}\circ g$, respectively.
The first two displacements are bounded by $x$ and the last
by $2x+\eps$, since $\unorm{f_y^{-1}-\id}=\unorm{f_y-\id}\le2x$.
This proves \eqref{factor}.
\end{proof}

\section{Proof of Theorem~\ref{thm1}}\label{sec6}

\subsection{Simultaneous approximation of the trace and the differential}
First suppose $a=b=0$ and fix an orientation-preserving boundary
homeomorphism $\psi$, a scale $c>1$ and an angle $\theta$.
For $H\in\cH$ put
\[
 \sigma_H=(H|_{\T})^{-1}\circ\psi,\qquad
 \eps_H=d(\sigma_H),\qquad s_H=\log\frac{c}{h(H)} .
\]
Call $H$ admissible if
\[
 H_z(0)=e^{\ii\theta}h(H),\qquad
 \eps_H\le1/256,\qquad s_H>\omega(\eps_H).
\]
Admissible maps exist even for $c$ arbitrarily close to one. Take $H_j$ from Corollary~\ref{seed}. Since
$H_j|_\T\to\psi$, uniform continuity of $\psi^{-1}$ gives
$(H_j|_\T)^{-1}\to\psi^{-1}$ uniformly. Hence $\eps_{H_j}\to0$.
Also $\log h(H_j)\to0$. For each $c>1$ we may therefore choose
$j$ so large that we have simultaneously
\[
 \eps_{H_j}\le1/256,\qquad
 \log h(H_j)<\tfrac12\log c,\qquad
 \omega(\eps_{H_j})<\tfrac12\log c .
\]
Then $s_{H_j}>\tfrac12\log c>\omega(\eps_{H_j})$, as required.

For each admissible $H$, fix a factorization \eqref{factor} of
$\sigma_H$ and take
\[
 t_1=m(\eta_1),\qquad t_2=m(\eta_2),\qquad
 t_3=s_H-t_1-t_2>m(\eta_3).
\]
Define the continuous maps
\[
 C_H=K_{\eta_1,t_1}\circ K_{\eta_2,t_2}\circ K_{\eta_3,t_3},
 \qquad E_H=H\circ C_H .
\]
Then $E_H|_\T=\psi$ and $E_H(0)=0$. Near zero each projection
in \eqref{scaledK} is inactive and each inner derivative equals
$e^{t_j}$. Thus $(E_H)_z(0)=ce^{\ii\theta}$ and
$(E_H)_{\bar z}(0)=0$. Moreover, $E_H$ maps the entire
annulus $e^{m(\eta_3)-t_3}<|z|<1$ into $\T$.

\begin{lemma}\label{approxfinal}
For every admissible $H$ there are admissible $T_j$ such that
\begin{equation}\label{diag}
 T_j\to E_H,\qquad h(T_j)\to c,\qquad C_{T_j}\to\id,\qquad
 E_{T_j}\to E_H .
\end{equation}
The convergences of maps are uniform on $\Db$.
\end{lemma}

\begin{proof}
Decrease $t_3$ in the definition of $C_H$ by $\delta$, where
$0<\delta<t_3-m(\eta_3)$, keeping $H$ and the other two factors
fixed. Denote the resulting map by $E_H^\delta$. Its boundary
values are still $\psi$. For fixed $\delta$, Lemma~\ref{finiteapprox}
gives maps $T\in\cH$ converging uniformly to $E_H^\delta$ with
\[
 T_z(0)=e^{\ii\theta}h(T),\qquad h(T)\to ce^{-\delta}.
\]
In particular, $\eps_T\to0$ and $s_T\to\delta>0$. Thus all
sufficiently late approximants are admissible. This is
the reason for decreasing $t_3$ before taking the limit.

Choose $\delta_j\downarrow0$ within the indicated range and an
admissible $T_j$ with
\[
 \unorm{T_j-E_H^{\delta_j}}<1/j,\qquad
 |h(T_j)-ce^{-\delta_j}|<1/j.
\]
By \eqref{projectscale} and uniform continuity of the fixed outer
maps, $E_H^{\delta_j}\to E_H$. This proves the first two limits
in \eqref{diag}. In particular, $\eps_{T_j}\to0$ and $s_{T_j}\to0$.
Each of the three circle factors for $\sigma_{T_j}$ tends to $\id$
by \eqref{factor}, and its nonnegative parameter is at most $s_{T_j}$.
Equation~\eqref{nearid} therefore gives $C_{T_j}\to\id$. Finally,
\[
 \unorm{E_{T_j}-E_H}\le\unorm{T_j-E_H}
                   +\unorm{E_H\circ C_{T_j}-E_H}\longrightarrow0 .
\]
Only the uniform continuity of the fixed map $E_H$ is used here.
\end{proof}

\subsection{Harmonic limits}
In the uniform metric of $C(\Db,\Db)$ consider
\[
 \cX=\overline{\{E_H:H\text{ is admissible}\}},\qquad
 \mathcal U_r=\{F\in\cX:\max_{|z|\le r}|F(z)|<1\}
 \quad(0<r<1).
\]
The space $\cX$ is nonempty and complete. Every element fixes zero
and has boundary values $\psi$. Each $\mathcal U_r$ is relatively
open. To see that it is dense, fix an admissible $H$ and take
$T_j$ as in Lemma~\ref{approxfinal}. For all sufficiently large $j$,
\[
 C_{T_j}(r\Db)\subset\tfrac{1+r}{2}\Db,\qquad
 \max_{|z|\le r}|E_{T_j}(z)|
 \le\max_{|w|\le(1+r)/2}|T_j(w)|<1.
\]
Thus maps in $\mathcal U_r$ approximate each $E_H$. Baire's theorem
\cite[Theorem~2.2]{R1991} shows that
\[
 \mathcal G=\bigcap_{j=2}^{\infty}\mathcal U_{1-1/j}
\]
is dense in $\cX$.

Fix $F\in\mathcal G$. By definition, $F(\D)\subset\D$.
Choose $E_{H_j}\to F$ and then, by Lemma~\ref{approxfinal},
admissible $S_j$ with
$\unorm{S_j-E_{H_j}}<1/j$ and $|h(S_j)-c|<1/j$.
Thus $S_j\to F$ uniformly on $\Db$. For each compact $K\subset\D$,
the sets $S_j(K)$ lie in a common compact subdisk, since
$\max_K|F|<1$ and there are only finitely many initial indices
to consider. Lemma~\ref{lem3} and uniqueness of the uniform limit
give $S_j\to F$ in $C^\infty_{\mathrm{loc}}(\D)$. Consequently $F$
is harmonic and
\begin{equation}\label{central}
 F(0)=0,\qquad F_z(0)=ce^{\ii\theta},\qquad F_{\bar z}(0)=0 .
\end{equation}

We verify that the limiting differential has full rank throughout
$\D$. Write
\[
 A=\rho(F)|F_z|,\qquad B=\rho(F)|F_{\bar z}|,\qquad
 q=\rho(F)^2 F_z\overline{F_{\bar z}} .
\]
Smooth convergence and \eqref{eq15} give $A\ge\rho$, $A\ge B$,
$AB=|q|$ and $q(0)=0$. The function $q$ is holomorphic.
If $q\equiv0$ then $B=0$. Otherwise the complement of its zero
set is connected, and there $v=\log(A/\sqrt{|q|})\ge0$ satisfies
\[
 \Delta v=|q|(e^{2v}-e^{-2v}).
\]
Indeed, $A>0$ allows passage to the limit in \eqref{eq5}.
The right side is a continuous nonnegative multiple of $v$, the
coefficient being $4|q|$ at $v=0$. An interior zero of $v$ would
imply $v\equiv0$ by the strong minimum principle, whereas $v(z)$
tends to infinity as $z\to0$ through points with $q(z)\ne0$.
Thus $A>B$ off the zeros of $q$, and at each zero $B=0$.
This proves $J_F=(A^2-B^2)/\rho(F)^2>0$.

Since the continuous extension of $F$ maps $\T$ into $\T$,
$F\colon\D\to\D$ is proper. Its image is open and closed in $\D$.
A proper local diffeomorphism onto $\D$ is a covering
\cite[Proposition~4.46]{L2013}, and $\D$ is simply connected.
Hence $F$ is a diffeomorphism. Its boundary values make it a
continuous bijection of the compact disk onto itself, and therefore
a homeomorphism.

\subsection{Multiplicity and normalization}
The maps $E_H$ form a dense set disjoint from $\mathcal G$, since
each sends an open annulus to $\T$. As $\mathcal G$ is also dense,
$\cX$ has no isolated points. In any nonempty relatively open ball
of $\cX$ we can choose two disjoint closed balls of positive radii
contained in its intersection with $\mathcal U_{1/2}$. Iterate this
construction in the interiors of the chosen balls. At stage $j\ge1$
take the closed balls inside $\mathcal U_{1-1/(j+1)}$ and of diameter
at most $2^{-j}$. Completeness gives a point of $\mathcal G$ for
each infinite binary sequence, and disjointness separates different
sequences. There are at most continuum many continuous maps on $\Db$,
since their values on a countable dense set determine them.
This proves the multiplicity assertion with all the data in
\eqref{central} fixed.

For general $a,b\in\D$, let $A_a(z)=(z-a)/(1-\bar a z)$ and define
$A_b$ similarly. For orientation-preserving $\varphi$, use the result
at zero with $\psi=A_b\circ\varphi\circ A_a^{-1}$ and write $G$ for
any of the resulting extensions. Then
\[
 F=A_b^{-1}\circ G\circ A_a,\qquad
 F_z(a)=\frac{1-|b|^2}{1-|a|^2}\,ce^{\ii\theta},\qquad
 F_{\bar z}(a)=0 .
\]
Here $A_a'(a)=(1-|a|^2)^{-1}$ and $(A_b^{-1})'(0)=1-|b|^2$
are both positive. These changes of coordinates preserve harmonicity.
For orientation-reversing $\varphi$, apply the result to
$\overline{\varphi}$ with prescribed image $\bar b$ and angle
$-\theta$, and conjugate the resulting maps in the target. Both
operations preserve distinctness. This proves Theorem~\ref{thm1}.
\hfill$\square$

\begin{corollary}\label{highorder}
For every integer $k\ge1$, there are continuum many extensions
$F$ as in Theorem~\ref{thm1} for which
\[
   \Hopf(F)=(g(z)\,dz)^2,\qquad \operatorname{ord}_a g\ge k ,
\]
where $g\not\equiv0$ is holomorphic on $\D$. In particular, every
zero of $\Hopf(F)$ has even order, and the zero at $a$ has order
at least $2k$.
\end{corollary}

\begin{proof}
In the normalized problem restrict $\cH$ to maps for which
$P'(z)=O(z^k)$ as $z\to0$. All rotations belong to this family.
Taking $n\ge k+1$ in \eqref{eq17} gives $Q_n'(z)=O(z^k)$.
Since $f_N(0)=0$, we also have $(Q_n\circ f_N)'(z)=O(z^k)$.
Thus Lemma~\ref{finiteapprox} and the subsequent construction
apply in the restricted family.

Let $G$ be any of the resulting normalized limits and write
$\Hopf(G)=q\,dz^2$. By \eqref{eq15}, the approximants $S_j$
satisfy $\Hopf(S_j)=q_j\,dz^2$ with $q_j=(P_j')^2$.
Local smooth convergence gives $q_j\to q$ locally uniformly on $\D$.
Since $|P_j'|=|q_j|^{1/2}$, the family $(P_j')$ is locally bounded.
By Montel's theorem a subsequence converges locally uniformly to a
holomorphic function $u$ on $\D$. Hence $q=u^2$. As each $P_j'$
vanishes to order at least $k$ at zero, Cauchy's formula gives
$u^{(m)}(0)=0$ for $0\le m<k$. If $u\equiv0$, then $G$ would be a
conformal automorphism of $\D$ fixing zero, contrary to $c>1$.

Target isometries, including conjugation, preserve the Hopf
differential. Precomposition with $A_a$ gives
$g=(u\circ A_a)A_a'$. Since $A_a(a)=0$ and $A_a'(a)\ne0$,
we have $\operatorname{ord}_a g=\operatorname{ord}_0 u\ge k$.
\end{proof}

\section{The Plateau problem of Fern\'andez and Mira}\label{sec:plateau}

Fern\'andez and Mira \cite[\S4]{FM2007} asked whether every
homeomorphism of $\T$ is the boundary trace of the hyperbolic
Gauss map of a complete surface of constant mean curvature $1/2$
in $\HH^2\times\R$. They answered this question for
orientation-preserving $C^{1,\alpha}$ diffeomorphisms,
$0<\alpha<1$ \cite[Theorem~17]{FM2007}. We identify $\HH^2$
with the Poincar\'e disk.
The value $H=1/2$ is the critical mean curvature for entire
vertical graphs in $\HH^2\times\R$. It is also the value
for which the hyperbolic Gauss map is harmonic and its Hopf
differential coincides, up to sign, with the Abresch--Rosenberg
differential \cite[Theorems~8 and~9]{FM2007}.
\begin{corollary}\label{cor:plateau}
Every homeomorphism $\varphi\colon\T\to\T$ is the boundary trace
of the hyperbolic Gauss map $G$ of a complete conformal immersion
$X\colon\D\to\HH^2\times\R$ of constant mean curvature $1/2$.
The image of $X$ is an entire vertical graph over $\HH^2$, and
$G\colon\D\to\D$ is a diffeomorphism extending homeomorphically
to $\Db$. For each choice of $a,b,c,\theta$ as in
Theorem~\ref{thm1}, there are continuum many such Gauss maps
with $G(a)=b$ and $DG(a)$ given by \eqref{jet}.
\end{corollary}

\begin{proof}
Take any extension $G$ given by Theorem~\ref{thm1}. Write
$\Hopf(G)=q\,dz^2$ and put
\[
 A=\rho(G)|G_z|,\qquad B=\rho(G)|G_{\bar z}|,\qquad M=\max\{A,B\}.
\]
Applying Proposition~\ref{rigidity} to $G$ if it preserves orientation
and to $\overline G$ otherwise gives $M\ge\rho$. The pullback metric is
\[
 G^*g_{\HH}=2\re(q\,dz^2)+(A^2+B^2)|dz|^2.
\]
Since $|q|=AB$, the smooth positive function $\tau_0=4M^2$ satisfies
\[
          A^2+B^2=\frac{\tau_0}{4}+\frac{4|q|^2}{\tau_0}.
\]
Thus $\{q,\tau_0\}$ are Weierstrass data for $G$ in the sense of
\cite[Definition~3 and (2.9)]{FM2007}. As $G$ has no singular points,
the representation theorem of Fern\'andez and Mira
\cite[Theorem~11]{FM2007} gives a conformal immersion $X$ of
constant mean curvature $1/2$ with hyperbolic Gauss map $G$.
Its induced metric $\lambda|dz|^2$ and the vertical component $u$
of its unit normal satisfy
\[
          \lambda\ge\lambda u^2=\tau_0=4M^2\ge4\rho^2.
\]
Hence the induced metric is complete and $u$ never vanishes.
The surface is therefore transverse to the vertical Killing field.
By the theorem of Hauswirth, Rosenberg and Spruck
\cite[Theorem~1.2]{HRS2008}, it is an entire vertical graph.
\end{proof}

\begin{remark}[Minimal graphs in the Heisenberg group]\label{rem:nil}
By Daniel and Hauswirth \cite[Corollary~3.3]{DH2009}, the
sister surface of $X$ in Corollary~\ref{cor:plateau} is an entire
minimal graph in the Heisenberg group $\mathrm{Nil}_3$. The two
immersions induce the same metric, and their harmonic Gauss maps
have opposite Hopf differentials \cite[\S2.3]{DH2009}.

If $\varphi$ preserves orientation, a direct construction also
realizes $G$ itself as the Gauss map of an entire minimal graph
in $\mathrm{Nil}_3$. Indeed, $G_z$ never vanishes and the metric
\[
  4\rho(G)^2|G_z|^2|dz|^2=\tau_0|dz|^2\ge 4\rho^2|dz|^2
\]
is complete. The result of Fern\'andez and Mira \cite{FM2009}, in the form
stated by Daniel and Hauswirth \cite[Theorem~2.4]{DH2009}, therefore
applies to $G$, preserving both its boundary trace and the prescribed
data at $a$.
\end{remark}

\section{Weakly monotone traces and other domains}\label{sec:weaktrace}

\subsection{Characterization of continuous boundary traces}

A homeomorphism of $\D$ onto itself may extend continuously to
$\Db$ and collapse an entire boundary arc to a point.
Theorem~\ref{thm:weaktrace} shows that every continuous trace of
such a homeomorphism can also be realized by a hyperbolic harmonic
diffeomorphism with the interior data of Theorem~\ref{thm1}.

A continuous map $\varphi\colon\T\to\T$ is \emph{weakly monotone of degree one}
if it admits a continuous nondecreasing lift $\beta$ with
$\beta(t+2\pi)=\beta(t)+2\pi$. We say that $\varphi$ is weakly
monotone of degree $-1$ if $\overline\varphi$ is weakly monotone
of degree one. Such maps are onto and may collapse arcs to points.

\begin{theorem}\label{thm:weaktrace}
A continuous map $\varphi\colon\T\to\T$ is the trace of a hyperbolic
harmonic diffeomorphism $F\colon\D\to\D$ extending continuously to
$\Db$ if and only if $\varphi$ is weakly monotone of degree $\pm1$.

For each such $\varphi$, $a,b\in\D$, $c>1$ and $\theta\in\R$, there
are continuum many such diffeomorphisms $F$ with trace $\varphi$, $F(a)=b$ and
differential \eqref{jet}. The two cases in \eqref{jet} correspond
to degrees $1$ and $-1$, respectively. Corollary~\ref{cor1} holds
with the same convention.
\end{theorem}

\begin{proof}[Necessity]
Let $F\colon\Db\to\Db$ be continuous and suppose that its restriction
to $\D$ is a homeomorphism onto $\D$. Properness of this restriction
gives $F(\T)\subset\T$. The degree of $F|_\T$ is the local degree
at the unique preimage of zero, hence is $\pm1$. In particular
$F(\T)=\T$. For $\xi\in\T$ we have
\[
 (F|_\T)^{-1}(\xi)=
 \bigcap_{n\ge1}\overline{(F|_\D)^{-1}\bigl(\D\cap B(\xi,1/n)\bigr)},
\]
with closures in $\Db$. The sets on the right are nested, compact
and connected, so every fiber is connected.

In degree one, suppose a lift $\beta$ satisfies $\beta(s)>\beta(t)$
for some $s<t<s+2\pi$. Choose a value strictly between them,
incongruent to either endpoint modulo $2\pi$. The lift takes this
value both in $(s,t)$ and in $(t,s+2\pi)$, since
$\beta(s+2\pi)=\beta(s)+2\pi$. The corresponding fiber then meets
both components of $\T\setminus\{e^{\ii s},e^{\ii t}\}$ and neither
endpoint, a contradiction. Thus $\beta$ is nondecreasing.
Conjugation gives the other case.
\end{proof}

\paragraph{Outline of the construction.}
The difficulty occurs in the boundary correction of
Section~\ref{sec6}. If the normalized trace $\psi$ collapses an arc,
the correction $(H|_\T)^{-1}\circ\psi$ collapses that same arc,
however closely $H|_\T$ approximates $\psi$. We can no longer make
the correction uniformly close to the identity on $\T$.

Instead, partition the \emph{target} circle into short arcs whose
endpoints have unique preimages. These preimages mark sectors in
the source disk (see Figure~\ref{fig:collapse}). We arrange that the correction moves points very
little on compact subdisks and keeps each sector within a slightly
larger one. Near $\T$ the map being corrected is constant along
radii, so the error there is controlled by the lengths of the
\emph{image} arcs. This is enough for the uniform approximation in
the Baire argument. Appendix~\ref{app:construction} gives the full
proof of sufficiency.

\begin{remark}\label{rem:weakapps}
Corollary~\ref{highorder} holds also for weakly monotone traces.
With the same restriction on $\cH$ and the choice $n\ge k+1$
in \eqref{eq17}, the approximants in Appendix~\ref{app:construction}
again converge smoothly on compact subsets of $\D$. The same
argument therefore gives a holomorphic square root of the Hopf
differential vanishing to order at least $k$ at $a$.

The proof of Corollary~\ref{cor:plateau} also applies. The resulting
Gauss map is a diffeomorphism of $\D$ onto itself and has a continuous
extension to $\Db$ with the prescribed trace. This extension is a
homeomorphism precisely when the trace is injective.
\end{remark}

\subsection{Jordan domains}

Let $h\colon\D\to\Omega$ be a Riemann map onto a bounded Jordan
domain. By Carath\'eodory's theorem $h$ extends homeomorphically
to the closures. We call $\varphi\colon\T\to\partial\Omega$ weakly
monotone of degree $\pm1$ if $h^{-1}\circ\varphi$ is. This includes
all homeomorphisms. The definition is independent of $h$, since the
transition maps are disk automorphisms.

\begin{corollary}[The intrinsic metric]\label{cor:jordan}
Equip $\Omega$ with its complete Poincar\'e metric of curvature $-1$.
Let $\varphi\colon\T\to\partial\Omega$ be weakly monotone of degree
$\pm1$. For $a\in\D$ and
$b\in\Omega$, let $L\colon T_a\D\to T_b\Omega$ be a similarity of
hyperbolic scale $c>1$ with orientation matching the degree of
$\varphi$. There are continuum many harmonic diffeomorphisms
$F\colon\D\to\Omega$ with continuous trace $\varphi$, $F(a)=b$
and $DF(a)=L$.
\end{corollary}

\begin{proof}
Writing the metric as $\rho_\Omega(w)^2|dw|^2$, we have
$\rho_\Omega(h(z))|h'(z)|=\rho(z)$, so $h$ is an isometry. Put $\widetilde b=h^{-1}(b)$. Apply Theorem~\ref{thm:weaktrace}
to $h^{-1}\circ\varphi$, $a,\widetilde b$ and
$(Dh_{\widetilde b})^{-1}L$. Each solution $G$ gives $F=h\circ G$
with the required data and scale
$c=\rho_\Omega(b)\norm{DF(a)}/\rho(a)$.
Conversely, applying the theorem to $h^{-1}\circ F$ gives the necessity
of weak monotonicity. At scale one the only possible solution is
an isometry realizing all the data, by Corollary~\ref{cor1}.
\end{proof}

When $\Omega\Subset\D$, we may instead restrict the metric of
$\D$ to $\Omega$. Two harmonic maps with the same continuous trace
then coincide. Their distance in $\D$ is subharmonic
\cite[Lemma~3.5]{BH2023} and vanishes on $\T$. Existence for all
boundary homeomorphisms imposes a further condition.
The next proposition is a hyperbolic analogue of Choquet's
converse to the Rad\'o--Kneser--Choquet theorem
\cite[\S3]{C1945}. For a different proof of the Euclidean
converse see Alessandrini and Nesi \cite[Theorem~1.2 and \S6]{AN2009}.

\begin{proposition}[The ambient metric]\label{prop:ambient}
Let $\Omega\Subset\D$ be a Jordan domain with the restriction of
$g_{\HH}$. If every orientation-preserving homeomorphism
$\T\to\partial\Omega$ is the continuous trace of a harmonic map
$\D\to\Omega$, then $\Omega$ is geodesically convex in $\D$.
\end{proposition}

\begin{proof}
Suppose that $\Omega$ is not geodesically convex.
Choose $a,b\in\Omega$ such that the hyperbolic geodesic
segment joining $a$ and $b$ is not contained in $\Omega$.

We claim that $\overline\Omega$ is not geodesically convex
either. Suppose otherwise. By applying a hyperbolic isometry,
we may assume that $a=0$. Since hyperbolic geodesics through
the origin are diameters, the geodesic convexity of
$\overline\Omega$ implies that
\[
 t\Omega\subset\overline\Omega,\qquad 0<t<1.
\]
Since $t\Omega$ is open and $\Omega$ is a Jordan domain,
we obtain
\[
 t\Omega\subset\operatorname{int}\overline\Omega=\Omega.
\]
In particular, $tb\in\Omega$ for every $0<t<1$,
contradicting the choice of $a$ and $b$.
In particular, $tb\in\Omega$ for every $0<t<1$,
a contradiction.
Choose a geodesic segment $I$ with endpoints in $\overline\Omega$
that leaves $\overline\Omega$. Parametrize the closure of a component
of $I\setminus\overline\Omega$ at constant speed by
$\gamma\colon[-1,1]\to\D$. Then $p=\gamma(-1),q=\gamma(1)\in
\partial\Omega$ and $m=\gamma(0)\notin\overline\Omega$.

Take an orientation-preserving homeomorphism $h\colon\T\to\partial\Omega$
with $h(-1)=p$, $h(1)=q$, and set
\[
 u_n(e^{\ii t})=
 \frac{\cos t+\ii n^{-1}\sin t}
      {\sqrt{\cos^2t+n^{-2}\sin^2t}},\qquad f_n=h\circ u_n .
\]
Each $u_n$ is an orientation-preserving circle diffeomorphism.
For almost every $t$, $f_n(e^{\ii t})\to\gamma(s(t))$, where
$s(t)=\operatorname{sgn}(\cos t)$. The Poisson integral $v$ of $s$
is a real-valued harmonic function with $v(0)=0$. Since $\gamma$
is an affinely parametrized hyperbolic geodesic, $V=\gamma\circ v$
is harmonic into $(\D,g_{\HH})$. Indeed, in Euclidean coordinates
on the source, its tension field satisfies
\[
 \tau(V)=\gamma'(v)\Delta v+
 (\nabla_{\gamma'}\gamma')(v)|\nabla v|^2=0.
\]
Moreover, $V(0)=\gamma(0)=m$ (see Figure~\ref{fig:geodesic}).

\begin{figure}[htbp]
\centering
\includegraphics[width=.83\linewidth]{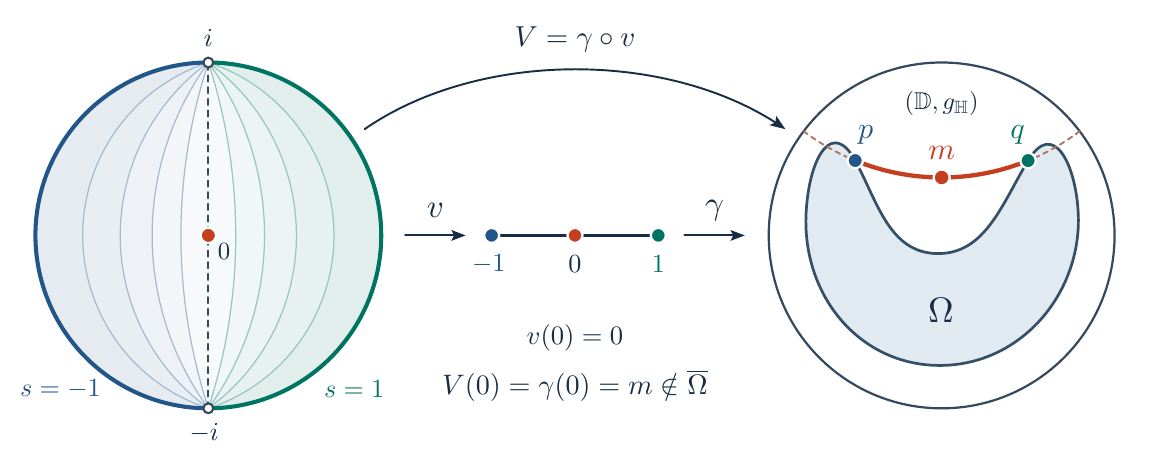}%
\caption{The curves on the left are level sets of the Poisson
integral $v$. The hyperbolic segment from $p$ to $q$ meets
$\overline\Omega$ only at its endpoints. Its midpoint is
$V(0)=\gamma(0)=m\notin\overline\Omega$.}\label{fig:geodesic}
\end{figure}

Let $F_n\colon\D\to\Omega$ extend $f_n$ harmonically. Both $F_n$
and $V$ are harmonic into $\D$ with images in a fixed compact subset.
Apply the submean inequality to $d_{\HH}(F_n,V)$ on circles about
zero and let the radius tend to one. Dominated convergence gives
\[
 0<d_{\HH}(m,\overline\Omega)
 \le d_{\HH}(F_n(0),m)
 \le \frac1{2\pi}\int_0^{2\pi}
        d_{\HH}\bigl(f_n(e^{\ii t}),\gamma(s(t))\bigr)\dd t .
\]
By dominated convergence the integral tends to zero as $n\to\infty$,
a contradiction.
\end{proof}

\clearpage
\appendix
\section{Construction for weakly monotone traces}\label{app:construction}

We prove the sufficiency assertion of Theorem~\ref{thm:weaktrace}.
As in Section~\ref{sec6} we first take $a=b=0$ and fix a weakly
monotone trace $\psi$ of degree one, $c>1$ and $\theta\in\R$.

\subsection{Boundary factors and interior estimates}

We use the factors $K_{\sigma,s}$ of \eqref{scaledK} for weakly
monotone maps $\sigma$ of degree one. The only use of full support
in Proposition~\ref{prop2} was to obtain strict positivity in
\eqref{eq40}. The measure $d\beta/(2\pi)$ is a nonatomic probability
measure because the lift $\beta$ is continuous, and the Fej\'er kernel
has only finitely many zeros in a period. This proves the same strict
inequality. In particular Lemma~\ref{finiteapprox} still applies.

We also use $d,M,\omega$ of Section~\ref{sec5} for this larger class.
By \eqref{mbound}, $\omega(t)\to0$ as $t\downarrow0$.
Lemma~\ref{three} holds with the last factor weakly monotone.
Indeed, the proof only inverts the diffeomorphism $f_y$, and
$f_y^{-1}\circ g$ is nondecreasing whenever $g$ is.

Let $C$ denote a finite composition of factors $K_{\sigma,s}$ with
$s\ge m(\sigma)$ and lifts of mean displacement zero. Write $S(C)$
for the sum of the parameters in this composition. Then
\[
 |C(z)|\ge |z|,\qquad C'(0)=e^{S(C)},\qquad
 \mathcal R_u(z):=K_{\id,u}(z)=\Pi(e^u z)\quad(u\ge0).
\]
Even if the number of factors is unbounded, we have
\begin{equation}\label{eq:weakcompact}
 S(C_j)\to0\quad\Longrightarrow\quad
 C_j\to\id\quad\text{locally uniformly in }\D .
\end{equation}
Indeed, $W=s+L_\sigma$ has nonnegative real part and $W(0)=s$.
For $s>0$ apply Schwarz's lemma to $(W-s)/(W+s)$ to obtain
\[
 |W(z)|\le D_R s\quad (|z|\le R<1),\qquad D_R=\frac{1+R}{1-R}.
\]
For $s=0$ we have $W\equiv0$. Fix $0<r<R<1$. If
$r\exp(D_R S(C_j))<R$, each successive factor acting on $r\Db$
has unprojected modulus at most $r\exp(D_R S(C_j))$ by induction.
Thus no projection is active. Adding the exponents gives
$|C_j(z)-z|\le r(\exp(D_R S(C_j))-1)$ for $|z|\le r$.

\subsection{An exact correction with control of the angles}

We use real lifts of angles, with all marked angles repeated modulo
$2\pi$. At each step the angular displacement is given by
\eqref{eq34}, including its continuous boundary values. This convention
fixes a lift of the argument of the composition along every ray.

\begin{lemma}\label{lem:marked}
Given $\eta,\eps>0$, there is $\delta>0$ with the following
property. Let $\sigma$ be a continuous nondecreasing lift of
degree one and let $a_1<\cdots<a_m<a_1+2\pi$ be marked angles
with distinct images modulo $2\pi$ under $\sigma$. Suppose that
$|\sigma(a_i)-a_i|<\delta$ for all $i$.
There is a composition $C$ as above with boundary map induced by
$\sigma$ and $S(C)<\eta$. Moreover, for $a_{m+1}=a_1+2\pi$,
\begin{equation}\label{eq:sectors}
 a_i-\eps\le\arg C(re^{\ii t})\le a_{i+1}+\eps
 \quad(0<r\le1,\ a_i\le t\le a_{i+1}).
\end{equation}
The marked set may be empty, in which case only the trace and
scale are prescribed.
\end{lemma}

\begin{proof}
Choose $\delta>0$ so small that
\[
 2\delta<1/256,\qquad \omega(2\delta)<\eta/2,\qquad
 3\bigl(8\sqrt{2\delta}+2\delta\bigr)<\eps/2.
\]
If there are marks, let $p$ be the increasing piecewise affine
lift sending $\sigma(a_i)$ to $a_i$, affine between consecutive
nodes. This is possible by the cyclic order of their images.
If there are no marks, take $p=\id$. In either case
$\unorm{p-\id}<\delta$ by linear interpolation. Thus
$\chi=p\circ\sigma$ fixes the marks and
$\unorm{\chi-\sigma}<\delta$.

\smallskip
\noindent\emph{Interpolation.}
Choose cyclically ordered nodes $x_j$ off the marks so that
the increments of $\chi$ between consecutive nodes are less
than $\delta/3$. Choose strictly ordered target values $y_j$
with $|y_j-\chi(x_j)|<\delta/3$ and $y_j\ne x_j$. When there
are marks, take $y_j$ in the same open interval between marks
as $x_j$. Indeed, first replace $\chi$ by
$(1-\nu)\chi+\nu\id$ with $0<\nu<1$ sufficiently small and then
perturb the finitely many values slightly. Repeat the pairs
$(x_j,y_j)$ by simultaneous translations through multiples of
$2\pi$. Any increasing lift $g$ taking
$x_j$ to $y_j$ satisfies $\unorm{g-\chi}<\delta$ by monotonicity.

In Lemma~\ref{interpolate} all nodes moved in the same direction.
Here we allow either sign for $v_j=y_j-x_j$ so that the paths
$x_j(t)=x_j+tv_j$, $0\le t\le1$, avoid the marks.
For $0<\lambda<1/2$ put
\[
 \xi_j(t)=e^{\ii(x_j(t)-\lambda\operatorname{sgn}v_j)},\qquad
 P_{j,t}(z)=\frac{\xi_j(t)+(1-\lambda)z}{\xi_j(t)-(1-\lambda)z}.
\]
The nodes remain uniformly separated. The diagonal calculation
in Lemma~\ref{interpolate}, with the indicated sign, gives
\[
 M_{ij}(t)=\lambda\im P_{j,t}(e^{\ii x_i(t)}),\qquad
 M(t)\longrightarrow\operatorname{diag}(\operatorname{sgn}v_j)
\]
uniformly in $t$ as $\lambda\downarrow0$. Here the indices run
over one period. For $v=(v_j)_j$ set $w(t)=M(t)^{-1}v$. Then
$w_j(t)\to |v_j|$ uniformly, so all entries are positive for
small $\lambda$. The holomorphic functions
\[
 f_t=\lambda\sum_j w_j(t)(P_{j,t}-1)
\]
satisfy $f_t(0)=0$, $\im f_t(e^{\ii x_j(t)})=v_j$ and
$\re f_t\ge-\lambda\sum_jw_j(t)>-\eta/2$ for small $\lambda$.

For fixed $\lambda$ take an integer
$J>\sup_{t,\,|z|\le1}|zf'_t(z)|$. At step $k=0,\ldots,J-1$ use
the circle lift $T_{k,1}$, where
\[
 T_{k,r}(u)=u+J^{-1}\im f_{k/J}(re^{\ii u})\qquad(0<r\le1).
\]
Each lift $T_{k,1}$ has mean displacement zero and carries
$x_j(k/J)$ to $x_j((k+1)/J)$. For the induced circle map $\sigma_k$,
\eqref{eq34} gives $L_{\sigma_k}=f_{k/J}/J$, hence
$m(\sigma_k)<\eta/(2J)$. Use the corresponding disk factors with
these minimal parameters, in order of increasing $k$. Their
composition $A$ has $S(A)<\eta/2$ and boundary lift $g$ as above.

\smallskip
\noindent\emph{Control at the marks.}
When marks are present the node paths stay a positive distance
from them. Thus on fixed angular neighborhoods of the marks,
\[
 |\im f_t(re^{\ii u})|\le C_0\lambda
 \qquad(0\le r\le1,\ 0\le t\le1),
\]
since the denominators in $P_{j,t}$ stay bounded away from zero.
Choose $\lambda$ sufficiently small before fixing $J$, so that
$C_0\lambda$ is less than the neighborhood radii and $\eps/2$.
Write $d_0=C_0\lambda/J$. If the current angle lies in
$[a_i-kd_0,a_{i+1}+kd_0]$, compare it with the endpoints of
this interval at the \emph{current radius} $r$. The map $T_{k,r}$
is increasing by the choice of $J$, and each endpoint moves by
at most $d_0$. The projection $\Pi$ preserves arguments.
Induction proves \eqref{eq:sectors} for $A$ with $\eps/2$.

\smallskip
\noindent\emph{Exact trace.}
The residual lift $\sigma\circ g^{-1}$ satisfies
\[
 \unorm{\sigma\circ g^{-1}-\id}=\unorm{\sigma-g}<2\delta .
\]
Apply Lemma~\ref{three} to this residual map and use the three disk
factors with minimal parameters. Their composition $B$ satisfies
$S(B)\le\omega(2\delta)<\eta/2$. Each of the three mean-zero
lifts in the proof of that lemma has displacement bounded by
$8\sqrt{2\delta}+2\delta$. By the Poisson formula \eqref{eq34},
the same bound holds at every radius. Hence $B$ changes any
argument by less than $\eps/2$. The composition $C=B\circ A$
has the asserted trace, scale bound and sector estimate.
\end{proof}

\subsection{Approximation with the trace fixed}

Let $\mathcal E$ consist of the maps
\[
 E=H\circ C\circ\mathcal R_u,\qquad H\in\cH,\quad u>0,
\]
where $C$ is a finite composition as above and
\[
 E|_\T=\psi,\qquad H_z(0)=e^{\ii\theta}h(H),\qquad
 \log h(H)+S(C)+u=\log c.
\]
To see that $\mathcal E$ is nonempty, take $H(z)=e^{\ii\theta}z$
and apply Lemma~\ref{lem:marked} without marks to
$e^{-\ii\theta}\psi$ with $\eta=\log c$. Set $u=\log c-S(C)>0$.
The purpose of the rightmost factor is that
\begin{equation}\label{eq:radialtrace}
 E(re^{\ii t})=\psi(e^{\ii t})\qquad(e^{-u}\le r\le1).
\end{equation}

Fix $E=H\circ C\circ\mathcal R_u\in\mathcal E$. We shall construct
$E_j=H_j\circ D_j\in\mathcal E$ such that
\begin{equation}\label{eq:weakapprox}
 H_j\to E,\qquad h(H_j)\to c,\qquad S(D_j)\to0,\qquad E_j\to E,
\end{equation}
with both map convergences uniform on $\Db$. Here $D_j$ includes
the rightmost radial factor.

\begin{figure}[htbp]
\centering
\includegraphics[width=.96\linewidth]{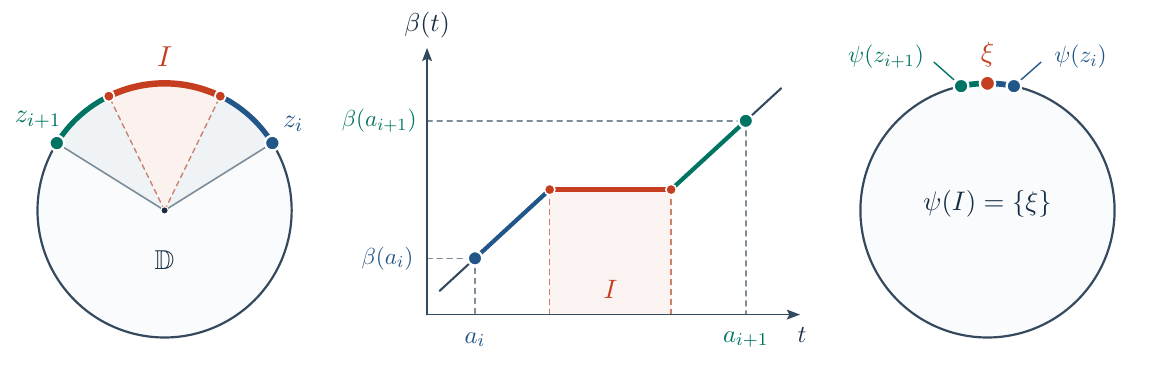}%
\caption{A weakly monotone trace $\psi(e^{\ii t})=e^{\ii\beta(t)}$.
The flat interval of $\beta$ corresponds to an arc $I$ that
$\psi$ sends to a single point $\xi$. The marked points
$z_i=e^{\ii a_i}$ and $z_{i+1}=e^{\ii a_{i+1}}$ are the unique
preimages of the endpoints of a short target arc.}\label{fig:collapse}
\end{figure}

Choose $0<\tau_j<u$ decreasing to zero. Partition the target circle
into arcs of angular length less than $1/j$ whose endpoints have
singleton fibers under $\psi$. Such partitions exist because the
nondegenerate fibers have disjoint interiors and are therefore
at most countable in number. Mark the preimages $e^{\ii a_i}$ of
the endpoints, in cyclic order. Even if a source arc contains
a nondegenerate fiber, its image is short, as illustrated in
Figure~\ref{fig:collapse}. For each $j$ take $\delta_j$ from
Lemma~\ref{lem:marked} with $\eta=\tau_j/4$ and $\eps=1/j$.

Apply Lemma~\ref{finiteapprox} to $H\circ C\circ\mathcal R_{u-\tau_j}$
with $j$ fixed. The approximants have derivative argument $\theta$
and scales tending to $ce^{-\tau_j}$. Their boundary lifts can be
chosen to converge uniformly to a fixed lift of $\psi$. At each
marked value the inverse lifts converge to the unique preimage.
Indeed, the preimages stay bounded by periodicity of the
displacements and uniform convergence, and every limit point
must map to that value. Since there are
only finitely many marks for this $j$, we may choose one approximant
$H_j\in\cH$ such that, writing
$\sigma_j=(H_j|_\T)^{-1}\circ\psi$ and $s_j=\log(c/h(H_j))$,
\[
 \unorm{H_j-H\circ C\circ\mathcal R_{u-\tau_j}}<1/j,\qquad
 \tau_j/2<s_j<2\tau_j,\qquad
 |\sigma_j(a_i)-a_i|<\delta_j
\]
for all marks, using the indicated lifts. In particular $H_j\to E$
uniformly and $h(H_j)\to c$.

The marked values of $\sigma_j$ are distinct modulo $2\pi$.
Lemma~\ref{lem:marked} gives $C_j$ with trace $\sigma_j$,
$S(C_j)<\tau_j/4$ and sector error at most $1/j$. Put
\[
 u_j=s_j-S(C_j)>0,\qquad D_j=C_j\circ\mathcal R_{u_j},\qquad
 E_j=H_j\circ D_j .
\]
Then $S(D_j)=s_j\to0$ and $E_j\in\mathcal E$. The radial factor
does not change the sector estimate.

To prove the last limit in \eqref{eq:weakapprox}, it suffices to
show $E\circ D_j\to E$ uniformly, since
$\unorm{E_j-E\circ D_j}\le\unorm{H_j-E}$. On $e^{-u}\Db$ this
follows from \eqref{eq:weakcompact}. If $|z|\ge e^{-u}$, then
$|D_j(z)|\ge|z|$, so \eqref{eq:radialtrace} applies to both points.
For $\arg z\in[a_i,a_{i+1}]$, the argument of $D_j(z)$ is within
$1/j$ of that interval. Choose a closest angle in the interval.
By construction, $\psi$ maps the arc $[a_i,a_{i+1}]$ onto a
target arc of angular length less than $1/j$. Thus, writing
$\omega_\psi$ for the modulus of continuity of
$t\mapsto\psi(e^{\ii t})$, we obtain
\[
 |E(D_j(z))-E(z)|\le 1/j+\omega_\psi(1/j).
\]
This proves \eqref{eq:weakapprox}.

\subsection{Harmonic limits and multiplicity}

Take the uniform closure $\cX=\overline{\mathcal E}$ in
$C(\Db,\Db)$. For $0<r<1$ the relatively open set
\[
 \mathcal U_r=\{F\in\cX:\max_{|z|\le r}|F(z)|<1\}
\]
is dense. Indeed, \eqref{eq:weakcompact} gives
$D_j(r\Db)\subset\frac{1+r}{2}\Db$ eventually, so the maps $E_j$
of \eqref{eq:weakapprox} belong to $\mathcal U_r$ for all large $j$.
Baire's theorem gives a dense set
$\mathcal G=\bigcap_{n\ge2}\mathcal U_{1-1/n}$.

For $F\in\mathcal G$, take $E^{(n)}\in\mathcal E$ tending uniformly
to $F$. Apply Lemma~\ref{finiteapprox} directly to each $E^{(n)}$
with errors less than $1/n$ in the uniform norm and the logarithm
of the scale. The resulting maps in $\cH$ converge uniformly to $F$,
their scales tend to $c$ and their derivative arguments are $\theta$.
Since $F(\D)\subset\D$, Lemma~\ref{lem3} gives local smooth
convergence. Thus $F$ is harmonic and satisfies \eqref{central}.

The positive Jacobian argument in Section~\ref{sec6} now applies
verbatim. Properness uses only $F(\T)\subset\T$, so the same covering
argument shows that $F$ is a diffeomorphism of $\D$ onto itself.
Every member of $\mathcal E$ maps an annulus into $\T$, whereas
every member of $\mathcal G$ maps $\D$ into $\D$. These two disjoint
dense sets exclude isolated points in $\cX$. The nested balls
argument of Section~\ref{sec6} therefore gives continuum many
solutions. The same normalization and conjugation treat arbitrary
$a,b$ and degree $-1$. Proposition~\ref{rigidity} gives the endpoint
criterion. This completes the proof of Theorem~\ref{thm:weaktrace}.\qed

\section*{Acknowledgments}
The first author is grateful to Professor Vladimir Markovi\'c
for valuable discussions on the harmonic extension problem
for arbitrary circle homeomorphisms.
Both authors thank him for his helpful comments on the
presentation of this paper.

\section*{Funding}
David Kalaj was partially supported by the Ministry of Education,
Science and Innovation of Montenegro through the projects
\emph{Mathematical Analysis, Optimization and Machine Learning}
(project reference 12/2-633/25-4916/2) and \emph{Complex-analytic
and geometric techniques for non-Euclidean machine learning:
theory and applications}.

Deguang Zhong was partially supported by the Guangdong Basic and
Applied Basic Research Foundation under grants 2022A1515110967
and 2023A1515011809.

\section*{Declaration on the use of AI}
The authors used ChatGPT (OpenAI) to assist with language editing,
to check references, to prepare the figures in \LaTeX, and to
develop and check the argument for
prescribing the differential at an interior point. The authors take
responsibility for the mathematical statements, proofs, references,
and final text.

\end{document}